\documentclass[12pt,a4paper]{article}
\usepackage{cite}
\usepackage{amsmath,amssymb,amsfonts}
\usepackage{algorithmic}
\usepackage{graphicx}
\usepackage{algorithm,algorithmic}
\usepackage{xcolor}
\usepackage{pgf,tikz}
\usetikzlibrary{arrows}
\usepackage{booktabs}
\usepackage{tikz}
\usetikzlibrary{arrows.meta, positioning, calc}
\usepackage{hyperref}
\hypersetup{hidelinks=true}
\usepackage{textcomp}
\usepackage{bm}
\usepackage[left=2cm, right=2.5cm, top=1.5cm, bottom=2cm]{geometry}
\def\BibTeX{{\rm B\kern-.05em{\sc i\kern-.025em b}\kern-.08em
   T\kern-.1667em\lower.7ex\hbox{E}\kern-.125emX}}
\newtheorem{proof}{Proof}
\newtheorem{nnassumption}{\bf Assumption}
\newenvironment{assumption}{\begin{nnassumption}\it}{
\end{nnassumption}}
\newtheorem{nncorollary}{\bf Corollary}
\newenvironment{corollary}{\begin{nncorollary}}{\hfill \hspace*{1pt}\hfill $\diamond$ \end{nncorollary}}
\newtheorem{nnclaim}{\bf Claim}
\newenvironment{claim}{\begin{nnclaim}\it}{\hfill \hspace*{1pt}\hfill $\diamond$ \end{nnclaim}}
\newtheorem{nntheorem}{\bf Theorem}
\newenvironment{theorem}{\begin{nntheorem}}{\hfill \hspace*{1pt}\hfill $\diamond$
\end{nntheorem}}
\newtheorem{nndefinition}{\bf Definition}
\newenvironment{definition}{\begin{nndefinition}}{\hfill \hspace*{1pt}\hfill $\circ$\end{nndefinition}}
\newtheorem{nnproposition}{\bf Proposition}
\newenvironment{proposition}{\begin{nnproposition}}{\hfill \hspace*{1pt}\hfill $\circ$
\end{nnproposition}}
\newtheorem{nnproblem}{\bf Problem}

\newtheorem{nnlemma}{\bf Lemma}

\newtheorem{nnremark}{\bf Remark}
\newenvironment{remark}{\begin{nnremark}}{\hfill \hspace*{1pt}\hfill $\circ$\end{nnremark}}

\date{}
\begin{document}
\title{State-feedback control by means of infinite-dimensional neural networks }
\author{Epiphane Loko\footnote{Corresponding author: {\tt dagbegnon-epiphane.loko@grenoble-inp.fr}. \newline Funding by the AAP IDEX-RI 2025 fund of Univ. Grenoble Alpes and the Strategic Fund of Karlsruhe Institute of Technology is gratefully acknowledged.}, Thomas Meurer, and Christophe Prieur
%\thanks{``'' }
%\thanks{  }
%\thanks{T. Meurer is with Digital Process Engineering Group, Karlsruhe Institute of Technology, Karlsruhe, Germany (thomas.meurer@kit.edu).}
%\thanks{Third C. Author is with 
%the Electrical Engineering Department, University of Colorado, Boulder, CO 
%80309 USA, on leave from the National Research Institute for Metals, 
%Tsukuba, Japan (e-mail: author@nrim.go.jp).}
}

\maketitle

%\begin{abstract}
\noindent \textbf{Abstract:} We introduce a novel neural network (NN) mathematical representation which consists of an infinity of layers, each containing infinitely many neurons. This architecture is modeled by a difference-delay equation in the form introduced by Hale. We first establish that such delay NN encompasses classical neural networks with a finite number of layers and/or neurons. We then provide a systematic procedure for constructing standard NNs from this generalized architecture. Furthermore, we investigate the stabilization of linear finite-dimensional systems by means of feedback laws generated from the proposed difference-delay neural network. As a consequence, our approach does not require any a priori restriction on the size of the NN and can instead be adapted to the memory capacity of the computer on which it is implemented. This result generalizes existing stabilization results based on NN state-feedback controllers, as well as those involving saturated actuator control. Finally, we demonstrate the effectiveness of the proposed methodology through applications to a vehicle system. 
%and to a class of unstable parabolic partial differential equations.

%\end{abstract}

%\begin{IEEEkeywords}

\section{Introduction}\label{sec:introduction}

Among the neural network representations available in the literature \cite{Bishop1994}, only a limited number considers architectures with infinitely many layers and/or neurons. To the best of our knowledge, the first work mentioning such a network, goes back to \cite{Neal2012bayesian} in which an infinite NN is introduced, where the network is characterized by an infinite number of hidden units (neurons). In \cite{Neal2012bayesian}, the author demonstrates that, contrary to common beliefs within the machine learning community, NNs with infinitely many neurons do not necessarily suffer from overfitting and can still be optimized numerically. Subsequently, in \cite{LeRoux2007continuous}, a mathematical framework for such networks is introduced through the concept of a continuous neural network, consisting of a single layer with infinitely many neurons. The authors further show that such continuous NNs can give rise to implementable algorithms with appealing theoretical and practical properties.

In 2018, the work \cite{Chen2018neural} introduced the \textit{ordinary differential neural network} (ODEnet), which provides a continuous-depth representation of neural networks with infinitely many layers and a finite number of neurons per layer. The dynamical formulation of ODEnet as an ordinary differential equation offers a convenient alternative to discrete architectures, as it avoids the need to explicitly track the dependence on the number of layers through iterative arguments \cite{LeRoux2007continuous,Solodskikh_2023_CVPR}. Moreover, this continuous formulation makes it possible to exploit the smoothness and stability properties of the underlying dynamical system, which can lead to improved performance and has contributed to successful applications in medical image analysis \cite{Chen2025survey,Wu2022nodeo,Xu2021multi}. More recently, \cite{Ch-Mircea-Bogdan} introduced the \textit{Distributed-Parameter Neural Network} (DiPaNet), extending the ODEnet framework to represent neural networks with both infinitely many layers and infinitely many neurons. However, it appears that DiPaNet represents only a particular class of NN with both infinite depth and width.
%to the best of our knowledge, no rigorous analysis has yet established DiPaNet as a homogenized limit of either the continuous NN proposed in \cite{LeRoux2007continuous} or the commonly used discrete NN \cite{Bishop1994}. 
%In particular, if DiPaNet is to be regarded as a general mathematical representation of NNs with infinitely many layers and neurons, it is essential to establish appropriate approximation procedures under which standard NNs with finitely many layers and/or neurons are recovered as limiting cases. To the best of our knowledge, such approximation and convergence results are currently lacking in the literature.

In this paper, we 
%argue that the absence of such approximation results can be explained by the fact that the DiPaNet model introduced in \cite{Ch-Mircea-Bogdan} constitutes only a particular instance of a broader class of NN representations involving infinitely many layers and infinitely many neurons. More specifically, one of the main contributions of this work is the 
introduce a novel NN model, formulated as a difference-delay equation and referred to as \textit{DelayNet}. We show that this representation not only includes the ODEnet/DiPaNet model of \cite{Chen2018neural,Ch-Mircea-Bogdan} as a special case, but also provides a unified framework capable of approximating both continuous NN \cite{LeRoux2007continuous} and classical discrete NN \cite{Bishop1994,Chen2018neural}. These results provide a unified perspective on several seemingly distinct NN representations and clarify the relationships between their corresponding approximations. Furthermore, we propose a systematic procedure for constructing an approximating classical discrete NN from the proposed DelayNet model.

Beyond their well-established use for function and system approximation \cite{Cybenko1989approximation}, neural networks have received comparatively less attention as tools for the stability analysis and stabilization of finite and infinite-dimensional systems \cite{Aydinoglu2021stability,Bishop1994,Newton2022stability}. In particular, the stabilization of control systems through NN-based state-feedback controllers remains relatively under-explored in the literature. Owing to the rich variety of nonlinear activation functions available in NNs, this line of research can be viewed as a natural extension of the classical problem of stabilization under actuator saturation \cite{bateman2003analysis,da2003local,kapila2002actuator,Sontag1990nonlinear,Sussmann1991stabilizability,tarbouriech2006stability,Teel1992global}. From this perspective, NN-based controllers provide a natural framework for incorporating amplitude constraints arising from physical, safety, or technological limitations. Furthermore, they may offer enhanced robustness with respect to model uncertainties and external disturbances \cite{Levin1993control,Wang2017neural}. Nevertheless, feedback stabilization of finite and infinite-dimensional systems using NN-based controllers remains a challenging problem. This difficulty stems from the intrinsic nonlinearities introduced by NNs, which arise not only from the nonlinear activation functions but also from the network parameters. For instance, in \cite{Yin-Arcak2021-stability}, a quadratic sector condition (see also \cite{fazlyab2020safety,fazlyab2019efficient,pauli2021training,Hedesh2024ensuring,jin2020stability,kim2018standard}) is employed to bound the nonlinearities induced by the NN, thereby enabling the stabilization of finite-dimensional systems. In light of existing NN-based stability results \cite{Aydinoglu2021stability,Newton2022stability}, the feedback control law proposed in \cite{Yin-Arcak2021-stability} is generated by a discrete NN with a finite number of layers and neurons. This naturally raises the more challenging question of whether the same stabilization result can be achieved without imposing any restriction on the depth and width of the NN. More specifically, can a stabilizing feedback controller be generated from a NN whose depth and width tend to infinity? Addressing this question would remove the need to impose an a priori bound on the size of the neural network. In practice, the effective network size would then be constrained only by the available memory and computational resources, potentially allowing to reduce approximation error. 

In the present work, we address this question by employing the proposed DelayNet, which allows for both infinite depth and infinite width. More precisely, we derive linear matrix inequality (LMI) conditions under which a feedback law generated by DelayNet stabilizes finite-dimensional linear systems. This result not only extends \cite{Yin-Arcak2021-stability}, but also builds upon our preliminary work \cite{LokoCDC2026}, in which we introduced a novel sector condition for handling the nonlinearities arising in continuous NNs and generating NN-based stabilizing feedback laws for finite-dimensional systems. We provide numerical example illustrating the effectiveness of the proposed approach. In particular, the simulations demonstrate that our method yields significantly less conservative estimates of the region of attraction than  \cite{Yin-Arcak2021-stability} which uses Integral Quadratic Constraints (IQCs) (see also \cite{Megretski1997system,VEENMAN20161} for general overviews on the IQC framework) and off-by-one IQCs \cite{Lessard2016analysis}. 
%We also extend the proposed framework to establish the local exponential stability of a class of unstable linear parabolic PDE and characterize an associated region of attraction. 

The paper is organized as follows. In Section~\ref{Sec-neural-approxi}, we introduce the difference-delay neural network and the corresponding approximation results. Section~\ref{Sec-Stab} is devoted to the stability analysis. The application is presented in Section~\ref{Sec-illus}. The proofs of stability results are provided in Section~\ref{Sec-Proof} and conclusions in Section~\ref{Sec-conclu}. More details and proofs about the NN architectures are postponed in Appendix in Section~\ref{Append}. 

%Beyond the theoretical contributions, we also provide numerical simulations comparing our approach with classical pole-placement linear feedback controllers. The results indicate that neural network-based controllers exhibit enhanced robustness and achieve improved convergence properties compared with their linear counterparts.

 \textbf{Notation:} $|\cdot|$ denotes the norm in $\mathbb{R},$ and $\|\cdot\|$ denotes the norm in $\mathbb{R}^n$ with $n\geq 1.$ $\lfloor x \rfloor$ denotes the entire part of a given real $x$. The uniform norm of the continuous function in a compact set is denoted by $\|\cdot\|_{\infty}.$ Let $\mathcal{X}:=C^0([0,1],\mathbb{R})$ and for any $N\in \mathbb{N}^*,$ $\mathcal{X}^{N}$ denotes the $N$-fold Cartesian product of $\mathcal{X}.$ For $x,y\in \mathbb{R}^{n},$ the relation $x\leq y$ is understood component-wise, i.e., $x_i\leq y_i$ for all $i\in \{1,\ldots,n\}.$ Similarly for $\underline{z}, \overline{z}\in \mathcal{X}^{N},$ $\underline{z}\leq \overline{z}$ means $\underline{z}_i(\tau)\leq \overline{z}_i(\tau)$ for all $\tau\in [0,1]$ and for all $i\in\{1,\ldots,N\}.$ For $z\in\mathcal{X}^{N},$ $z\geq 0$  means $z_i(\tau)\geq 0$ for all $\tau\in [0,1]$ and for all $i\in\{1,\ldots,N\}.$ For any $\underline{v},\overline{v}\in \mathcal{X}^{N},$ we denote $\mathcal{I}(\underline{v},\overline{v}):=\{v\in \mathcal{X}^{N},\ \underline{v}(\tau)\leq v(\tau)\leq\overline{v}(\tau), \ \forall \tau\in [0,1]\}.$
For $\varphi\in C(\mathbb{R}, \mathbb{R}),$ $\varphi(y)$ when $y\in \mathbb{R}^n$ means $(\varphi(y_1),\ldots,\varphi(y_n)).$ For any $v\in\mathcal{X},$ $\varphi(v)$ corresponds to $\varphi\circ v$ and if $v=(v_1,\ldots,v_{N})\in \mathcal{X}^{N},$ $\varphi(v)=(\varphi(v_1),\ldots,\varphi(v_{N})).$ The identity function is denoted $I_d.$ For a given symmetric matrix $Q\in \mathbb{R}^{n\times n},$ $Q\succ 0,$ (resp. $Q\prec 0$) means it is positive-definite (resp. negative-definite) and $Q\succeq 0$ means it is positive semi-definite. For a given vector $y^*\in \mathbb{R}^n,$ we define for any $r>0,$ $\varPi_r(Q,y^*):=\{y\in \mathbb{R}^n:\ (y-y^*)^{\top}Q(y-y^*)\leq r\}.$ The symbol $\star$ in a given matrix stands for symmetric block and $I_m$ is the identity matrix of $\mathbb{R}^{m\times m}.$ An integral of a vector function should be understood componentwise.

\section{Neural network architectures}\label{Sec-neural-approxi}
%\subsection{Some existing neural networks}
The standard bias-free feedforward neural network can be represented by the following equations: for any $y\in\mathbb{R}^n$,
\begin{subequations}\label{syst-NN-nlf}
	\begin{align}
	\mathcal{Z}_0&=\mathcal{L}_0y, \label{Zokf}\\
	\mathcal{Z}_i&=\Psi_i\left(\mathcal{W}_i\mathcal{Z}_{i-1}\right), \ \quad \forall i\in \{1, \ldots,\bar{\ell}\} \label{Zikf}\\
	\mathcal{U}&= \mathcal{W}_{\bar{\ell}+1}Z_{\bar{\ell}},\label{Ukf}
	\end{align}
\end{subequations}
where $\mathcal{L}_0\in \mathbb{R}^{n_0\times n}$ is the lifting matrix,  $\mathcal{W}_{\bar{\ell}+1}\in \mathbb{R}^{p\times n_0},$ is the hidden to output matrix, $\mathcal{W}_i\in \mathbb{R}^{n_0\times n_0}$ are the hyper-parameter matrices and $\Psi_i\in C(\mathbb{R}^{n_0}, \mathbb{R}^{n_0})$ for $i\in\{1,\ldots,\bar{\ell}\},$ are the activation functions. The vector $\mathcal{Z}_i$ represents the state of layer $i$, while $\mathcal{Z}_i^j$ denotes the state of the $j$-th neuron in that layer. Thus, for a given input $y$, the neural network \eqref{syst-NN-nlf} produces the output $\mathcal{U}$ by taking a weighted combination of the neuron states in the final hidden layer $\bar{\ell}$ (see \eqref{Ukf}).

In the representation \eqref{syst-NN-nlf}, the NN consists of $\bar{\ell}$ layers, each containing $n_0$ neurons. In practice, these size parameters must be selected according to the intended application of the NN and the desired performance. For instance, when NNs are employed to approximate continuous functions, \cite{Neal2012bayesian} points out that a network with a small number of neurons can represent only a limited class of functions, which may not contain the target function. To address this limitation, the author introduced the concept of an infinite NN, characterized by an infinite number of neurons. Contrary to the prevailing belief in the machine learning community at the time, it was shown that having an arbitrarily large number of neurons does not necessarily lead to overfitting and that such networks can still be optimized numerically. This line of research was further developed in \cite{LeRoux2007continuous}, where the authors introduced a mathematical equation of continuous NNs together with an implementable computational procedure.
%This suggests a promising applications of NNs, whenever the size is not need to be restricted. A main challenging question is whether there is a general mathematical representation of NN which has both infinite depth and infinite width. 

To represent NNs with infinitely many layers, the authors of \cite{Chen2018neural,Ch-Mircea-Bogdan} introduced the ODEnet: 
	\begin{align*}
	\dot{Z}(s)=f(s,Z(s)),\ s\in [0,T].
	\end{align*}  
Here, the vector $Z(s)\in\mathbb{R}^{n_0}$ represents the state of the layer indexed by the continuous variable $s$, while $n_0$ denotes the number of neurons. However, a limitation of ODEnet is that it appears to represent only a particular class of neural networks with infinitely many hidden layers. Indeed, a straightforward discretization of the ODEnet yields
\begin{align*}
\mathcal{Z}_{i}=\mathcal{Z}_{i-1}+f_i(\mathcal{Z}_{i-1}),\quad f_i(\cdot)=f(i, \cdot)
\end{align*} which corresponds to \eqref{Zikf} with in particular $\Psi_i=f_i+I_d$ and $\mathcal{W}_i=I_{n_0}.$ Thus, the ODEnet framework appears to extend only the class of finite-depth NNs satisfying the specific structural constraints $\Psi_i=f_i+I_d$ and $\mathcal{W}_i=I_{n_0}$. This observation motivates the development of a more general NN representation capable of capturing architectures with both infinite depth and infinite width. More precisely, we seek a model whose discretization recovers the discrete NN \eqref{syst-NN-nlf}, without imposing the restrictive conditions $\Psi_i=f_i+I_d$ and $\mathcal{W}_i=I_{n_0}$. Such a framework should, in particular, encompass the continuous NN representations introduced in \cite{LeRoux2007continuous,Neal2012bayesian}.
%In order to have a continuum of neurons as in \eqref{syst-CNN}, a distributed-parameter extension of the ODEnet is recently proposed in \cite{Ch-Mircea-Bogdan} as
%	\begin{align*}
%	z(\tau,s)=z(\tau,0)+\int_0^s\sigma\left(r,\int_0^1 z(\nu,r)d\nu\right)dr.
%	\end{align*} 

 We introduce the following difference-delay NN, referred to as \textit{DelayNet} to represent NNs with both infinitely many layers and infinitely many neurons. For any input $y\in\mathbb{R}^n$ and any $\tau\in[0,1]$, the network is described by 
	\begin{subequations}\label{Neutral-NN}
		\begin{align}
		z(\tau,r)&=L(\tau,r)y, \quad \forall r\in[-\delta,0],\label{Neutral-NN-zt-s-}\\
		z(\tau,s)&= \phi\left(s,\int_0^1 w(\tau,\nu,s)z(\nu,s-\delta)d\nu\right)\hspace{-0.8ex}, \ s\in[0,\ell]\label{Neutral-NN-zt-s} \\
		u&=\int_0^1 \overline{w}(\tau)z(\tau,\ell),d\tau,\label{Neutral-NN-u}
		\end{align}
	\end{subequations}
where $z$ denotes the network state, $w$ and $\overline{w}$ are weight functions, $L$ specifies the lifting function, and $\phi$ denotes the activation function. The variables $\tau$ and $s$ parameterize the neuron and layer continua, respectively, while the parameter $\delta>0$ introduces a delay coupling successive layers. The network output is denoted by $u$. To the best of our knowledge, the representation \eqref{Neutral-NN} is novel and has not previously been introduced in the literature as a neural network architecture.

Throughout this paper, in order to ensure the existence and the continuity of the solution $z$ of \eqref{Neutral-NN}, we make the following assumptions
\begin{assumption}\label{Assump-continuity}
	 The function $\phi:[0,\ell]\times\mathbb{R}\to\mathbb{R}$ is globally Lipschitz with Lipschitz constant $C_{\phi}$ and $\phi(s,0)=0$ for all $s\in[0,\ell]$. The function $L:[0,1]\times [-\ell,0]\to \mathbb{R}^{1\times n}$ is continuous. The functions $w(\cdot,\nu,\cdot):[0,1]^2\times[0,\ell]\to\mathbb{R}$ and $\overline{w}:[0,1]\to\mathbb{R}^p$ are continuous and the function $w(\tau,\cdot,s): [0,1]\to\mathbb{R}$ is continuous except possibly at finitely many points, where it has finite left and right limits 
\end{assumption} 
\begin{assumption}\label{L0ini}
	For any $y\in \mathbb{R}^n,$ and any $\tau\in [0,1]$
	\begin{align*}
	L(\tau,0)y=\phi\left(0,\int_0^1 w(\tau, \nu,0)L(\nu,-\delta)yd\nu\right).
	\end{align*}
\end{assumption}
 
The model \eqref{Neutral-NN} is a particular class of neutral functional retarded equations studied in \cite[Chapter 12]{Hale2013-introduction}  with respect to $s\in[-\delta,\ell].$ Given $y\in \mathbb{R}^n,$ since $\phi$ is globally Lipschitz, and $L, w, \overline{w}$ are uniformly continuous with $L$ satisfying Assumption~\ref{L0ini}, using Theorem~2.1 and Theorem~2.2 in \cite[Chapter 12]{Hale2013-introduction}, \eqref{Neutral-NN} admits a unique solution $(z,u)\in C([0,1]^2\times [-\delta,\ell], \mathbb{R})\times \mathbb{R}^p.$

\subsection{Approximation and homogenization of NNs}\label{Sec-Approx-Results}
The objective of this section is to establish that DelayNet \eqref{Neutral-NN} provides a general NN representation encompassing both infinitely many layers and infinitely many neurons. 
%More precisely, we show that an appropriate discretization of DelayNet \eqref{Neutral-NN} with respect to both variables $\tau$ and $s$ recovers the standard NN \eqref{syst-NN-nlf}. Conversely, we establish that a suitable sequence of discrete NNs of the form \eqref{syst-NN-nlf} converges to a DelayNet of the form \eqref{Neutral-NN}. These results are formalized in the following theorems.
\begin{theorem}[From infinite to finite layers \& neurons]\label{Cor-nlf}
	Let $\ell, \varepsilon, R$ be some positive constants, let
	$L, w , \overline{w}, \phi$ satisfying Assumption \ref{Assump-continuity}. Assume that, for all $y \in \mathbb{R}^n$ and all $\tau \in [0,1]$,
	\begin{align}
	L(\tau,0)y=\phi\left(0,\int_0^1 w(\tau, \nu,0)L(\nu,0)yd\nu\right).\label{ini-L0}
	\end{align} Then, there exists $\delta \in (0,\ell]$ such that the system \eqref{Neutral-NN} is well-posed. Moreover, there exists $n_0, \bar{\ell}\in \mathbb{N}^*,$ matrices $\mathcal{L}_0,$ $\mathcal{W}_{\bar{\ell}+1},$ $\mathcal{W}_i$ and continuous functions $\Psi_i$ such that for any $y\in \mathbb{R}^n,$ the system \eqref{syst-NN-nlf} is well-posed and for any $y\in B(0,R),$
	\begin{align}
	\|u-\mathcal{U}\|\leq \varepsilon.\label{u-mathU}
	\end{align}
\end{theorem}

This result establishes that, for given parameter functions $L$, $w$, $\overline{w}$, and $\phi$, there exists a sufficiently small delay $\delta$ such that the output of the corresponding DelayNet \eqref{Neutral-NN} is well-defined and can be made arbitrarily close to the output of a standard NN \eqref{syst-NN-nlf}, provided that both networks are initialized with the same input belonging to a prescribed compact set. In this reasoning, the delay $\delta$ depends on $\ell$ and  $\varepsilon$. Alternatively, one may consider a DelayNet \eqref{Neutral-NN} with a prescribed delay and relax condition \eqref{ini-L0} into Assumption~\ref{L0ini}, while ensuring the existence of $\varepsilon>0$ for which \eqref{u-mathU} holds. In other words, Theorem~\ref{Cor-nlf} can alternatively be formulated as follows.

\begin{proposition}[Alternative formulation of Theorem~\ref{Cor-nlf}]\label{Prop-alter}
	Consider a DelayNet \eqref{Neutral-NN} and assume that Assumptions~\ref{Assump-continuity} and~\ref{L0ini} hold. Then, there exist $n_0,\bar{\ell}\in\mathbb{N}^*$, matrices $\mathcal{L}_0$, $\mathcal{W}_{\bar{\ell}+1}$, $\mathcal{W}_i$, and functions $\Psi_i$ such that, for every $y\in\mathbb{R}^n$, the NN \eqref{syst-NN-nlf} is well-posed. Moreover for any $R>0,$ there exists $\varepsilon>0$ such that, for every $y\in B(0,R)$, \eqref{u-mathU} holds.
\end{proposition}

This proposition shows that, starting from a given well-posed DelayNet \eqref{Neutral-NN}, one can construct a NN \eqref{syst-NN-nlf} with sufficiently large width $n_0$ and depth $\bar{\ell}$ such that its output approximates that of the DelayNet with an error bounded by some $\varepsilon>0$. Such $\varepsilon$ is directly related to $\delta$ and thus shows that: achieving an arbitrarily small approximation error requires choosing $\delta$ sufficiently small that satisfies Assumption~\ref{L0ini}.

\begin{remark}[NN \eqref{syst-NN-nlf} construction procedure from \eqref{Neutral-NN}]\label{Remark-construction}
In Theorem~\ref{Cor-nlf}, we only establish the existence of a NN \eqref{syst-NN-nlf} for the sake of readability. We now provide a systematic procedure for constructing the matrices $\mathcal{L}_0$, $\mathcal{W}_i$, $\mathcal{W}_{\bar{\ell}+1}$ and the activation functions $\Psi_i$ in \eqref{syst-NN-nlf} from the DelayNet \eqref{Neutral-NN}. For a given $\varepsilon>0$, choose $\delta>0$ and $\eta>0$ sufficiently small as
	\begin{align*}
	|s-s'|\leq \delta \ &\Rightarrow \ \|L(\tau,s)-L(\tau,s')\|\leq \varepsilon, \ \forall \tau\in [0,1],\\
	|\tau-\tau'|\leq \eta \ &\Rightarrow \ \|L(\tau,s)-L(\tau',s)\|\leq \varepsilon, \ \forall s\in [-\ell,0].
	\end{align*}
	Such $\delta$ and $\eta$ exist thanks to the uniform continuity of $L$ on $[0,1]\times[-\ell,0].$ We then define  $\bar{\ell}=\lfloor\frac{\ell}{\delta}\rfloor+1,$ $n_0:=\lfloor\frac{1}{\eta}\rfloor+1$ and the row vectors $\mathcal{L}_0^j$ and $\mathcal{W}_{\bar{\ell}+1}^j$ respectively for matrices $\mathcal{L}_0$ and $\mathcal{W}_{\bar{\ell}+1}$ as
	\begin{align*}
	\mathcal{L}_0^j:=L((j-1)\eta,\ell-\bar{\ell}\delta),\  \mathcal{W}_{\bar{\ell}+1}^j=\overline{w}((j-1)\eta).
	\end{align*} 
	Similarly, for any $i\in \{1,\ldots,\bar{\ell}\},$  we define 
	\begin{subequations}
		\begin{align*}
		\mathcal{W}_i^{jk}&:=w((j-1)\eta,(k-1)\eta,(i-1)\delta), \\ \Psi_i(\cdot)&:=\phi((i-1)\delta,\cdot),
		\end{align*} 
	\end{subequations} where $\mathcal{W}_i^{jk}$ denotes the $(j,k)$-th entry of the matrix $\mathcal{W}_i.$ 
\end{remark}

In the light of Theorem~\ref{Cor-nlf}, the following result presents the homogenization part, allowing to deduce DelayNet \eqref{Neutral-NN} as the limit of a sequence of NN \eqref{syst-NN-nlf}. 
\begin{theorem}[From finite to infinite layers \& neurons]\label{Cor-homo}
	 Consider a diverging sequence $(\bar{\ell}_N)_N$ of entire numbers and a sequence of model \eqref{syst-NN-nlf}, i.e.
	\begin{subequations}
		\begin{align*}
		\mathcal{Z}_0^{M}&=\mathcal{L}_0^My, \\
		\mathcal{Z}_{i_N}^{M}&=\Psi_{i_N}\left(\mathcal{W}_{i_N}^{M}\mathcal{Z}_{i_N-1}^{M}\right),\quad \forall  i_N\in \{1, \ldots,\bar{\ell}_N\} \\
		\mathcal{U}^{M}_N&= \mathcal{W}_{\bar{\ell}_N+1}^{M}Z_{\bar{\ell}_N}^{M},
		\end{align*}
	\end{subequations}
	where $\mathcal{L}_0^M\in \mathbb{R}^{M\times n},$  $\mathcal{W}_{\bar{\ell}_N+1}^M\in \mathbb{R}^{p_N\times M},$ $\mathcal{W}_{i_N}^M\in \mathbb{R}^{M\times M}$ and globally Lipschitz $\Psi_{i_N}\in C(\mathbb{R}^{M}, \mathbb{R}^{M}).$ Assume that for any given $N\in \mathbb{N}^*$ the sequences $(\mathcal{L}_0^M)_M,$ $(\mathcal{W}_{\bar{\ell}_N+1}^M)_M,$ and $(\mathcal{W}_{i_N}^M)_M$ are consistent and of bounded variation in the sense of \cite[Definition 4]{Ch-Mircea-Bogdan}. Assume also that for any $M\in \mathbb{N}^*,$ $(\mathcal{W}_{1}^M,\ldots,\mathcal{W}_{\bar{\ell}_N}^M)_{N},$ $(\Psi_{1},\ldots,\Psi_{\bar{\ell}_N})_{N},$ $(\mathcal{W}^M_{\bar{\ell}_N+1})_N$ are uniformly bounded, equicontinuous\footnote{Equicontinuity of a given sequence refers to the equicontinuity of the corresponding interpolant function, see \cite[Definition 9]{Ch-Mircea-Bogdan}.} and bounded of variation sequences such  that for any $N\in \mathbb{N}^*,$ and $i_N\in \{1,\ldots,\bar{\ell}_N\},$
	\begin{align*}
	\|\mathcal{W}_{i_N}^M-\mathcal{W}_{i_N-1}^M\|_{\infty}\leq \frac{1}{\bar{\ell}_N},\
	\|\Psi_{i_N}-\Psi_{i_N-1}\|_{\infty}\leq \frac{1}{\bar{\ell}_N}.
	\end{align*} 
	Then, there exist positive constants $\ell, \delta,$ functions $L,$ $\Phi,$ $w,$ $z$ and vector $u$ such that the model \eqref{Neutral-NN} is well-posed. Moreover, there exists a subsequence $(\widetilde{\mathcal{U}}_N^M)$ of $(\mathcal{U}_N^M)$ such that for any $R>0$ and any $y\in B(0,R),$  
	\begin{align*}
	\lim_{N\to+\infty}\left(\lim_{M\to+\infty}\|u-\widetilde{\mathcal{U}}_N^M\|\right)=0.
	\end{align*}  
\end{theorem}

Thanks to the above results, we conclude that any output generated from NN \eqref{syst-NN-nlf} can be also obtained from \eqref{Neutral-NN} with an approximation error $\varepsilon>0$ that can be chosen arbitrarily small. Consequently, to avoid imposing a priori restrictions on the size of the NN in the subsequent analysis, we may work directly with the DelayNet \eqref{Neutral-NN} rather than with the NN \eqref{syst-NN-nlf}. The construction procedure described in Remark~\ref{Remark-construction} can then be used to recover suitable finite-dimensional and computationally implementable parameters. The technical details of this construction, as well as the proofs of the approximation/convergence results, rely on standard compactness arguments, including the Arzelà-Ascoli theorem, and are therefore deferred to the appendix Section \ref{Append} to facilitate readability.

%\begin{remark}[From DelayNet to ODEnet \& DipaNet]
% Existing infinite-depth neural network models typically rely on either ordinary differential equations (with a finite number of neurons)
%
%Unlike the DelayNet \eqref{Neutral-NN}, neither \eqref{ODEnet} nor \eqref{DipaNet} explicitly involves delays. Nevertheless, these architectures may be viewed as particular instances of \eqref{Neutral-NN}. Indeed, since the approximations \eqref{syst-CNN} and \eqref{syst-NN-nlf} are derived from \eqref{Neutral-NN}, it is sufficient to show that the standard discretizations of \eqref{ODEnet} and \eqref{DipaNet} can be recovered from these approximations. Thus, discretizing \eqref{ODEnet} yields
%\begin{align*}
%Z_{i}=Z_{i-1}+f_i(Z_{i-1}),
%\end{align*} which corresponds to \eqref{syst-NN-nlf} with $\Psi_i=f_i+I_d$ and $w=I_d.$ Similarly, the discretization of \eqref{DipaNet} gives
%\begin{align*}
%z_i(\tau)=z_0(\tau)+\sigma_i\left(\int_0^1 z_{i-1}(\nu)d\nu\right),
%\end{align*} which is \eqref{syst-CNN} with $w_i=I_d$ and $\Phi_i=\sigma_i+I_d.$
%	
%\end{remark}
\section{Stability and robustness using Delaynet \eqref{Neutral-NN}}\label{Sec-Stab}

\subsection{Problem statement and assumptions}
Consider the following linear control system
\begin{equation}
\dot{y}=Ay+Bu+B_{d} d,
\qquad
y(0)=y_0,
\label{syst-EDO}
\end{equation}
where $y\in\mathbb{R}^n$ is the state, $y_0\in\mathbb{R}^n$ is the initial condition, $u\in\mathbb{R}^p$ the control input, and $d\in\mathbb{R}^m$ a bounded disturbance. $A\in\mathbb{R}^{n\times n}$, $B\in\mathbb{R}^{n\times p}$, and $B_d\in\mathbb{R}^{n\times m}$. 

An interesting question is whether one can generate a state-feedback controller $\mathcal{U}$, given by the output of the NN \eqref{syst-NN-nlf}, to achieve the stabilization of system \eqref{syst-EDO}. For instance, in \cite{Yin-Arcak2021-stability}, such a stabilization problem is addressed for a class of discrete-time systems in the absence of disturbances. More recently, in \cite{LokoCDC2026}, we extended the approach developed in \cite{Yin-Arcak2021-stability} by considering a NN with infinite width but finite depth $\bar{\ell}$.

In both of these contributions, the NN employed to construct the feedback law is constrained to have finite depth. Consequently, verifying the conditions established in \cite{LokoCDC2026,Yin-Arcak2021-stability} requires the NN to have a finite and fixed size, which may result in limited performance or even prevent the desired conditions from being satisfactorily met \cite{Sussmann1991stabilizability,Teel1992global}. This naturally leads to the more ambitious and challenging question of whether the stabilization results established in \cite{LokoCDC2026,Yin-Arcak2021-stability} can still be achieved when both the depth and the width of the NN are infinite. A positive answer would extend the existing results while making the size of the NN constrained only by the capacity of the computer available for its implementation.

In this work, we tackle this problem by employing the DelayNet \eqref{Neutral-NN} to construct a stabilizing state-feedback controller $u$ for system \eqref{syst-EDO}.

One may question the motivation for employing a nonlinear feedback $u$ when linear feedback is already capable of globally stabilizing \eqref{syst-EDO}. A key reason lies in the widespread use of bounded feedback control \cite{bateman2003analysis,da2003local,kapila2002actuator}, \cite{Sontag1990nonlinear,Sussmann1991stabilizability,tarbouriech2006stability}, \cite{tarbouriech20052,Teel1992global} as a stabilization strategy, which is itself motivated by the fact that physical and technological constraints inherently impose limitations on the amplitude of control inputs. As is well established, ignoring such amplitude constraints can result in degraded performance or even lead to instability \cite{campo1990robust}. Nonlinear feedback controls derived from neural networks are particularly well-suited to model control inputs subject to such amplitude limitations, since the activation functions commonly used, including saturation, hyperbolic tangent, are themselves bounded. For instance, unlike linear feedback, given a prescribed bound $u_{\max},$ and any $\varepsilon>0,$ one can explicitly construct a stabilizing control law $u=\phi(Ky)$ for \eqref{syst-EDO} satisfying $\phi(Ky)\leq u_{\max}$ and $|Ky|\geq \varepsilon$ for any $y$ \cite{Sontag1990nonlinear}.

%Moreover, by using Theorem~\ref{Cor-nlf} and Remark~\ref{Remark-homo}, we provide an implementable procedure to design a stabilizing control $\mathcal{U}$ from NN \eqref{syst-NN-nlf} which is sufficiently close to $u.$ Thus, this work does not only extend the ones in \cite{LokoCDC2026,Yin-Arcak2021-stability}, but it also provides a systematic and constructive procedure to recover the existing and implementable stabilizability conditions when using the standard NN \eqref{syst-NN-nlf}.
%Despite the aforementioned contributions, it is still an open question whether stabilization of \eqref{syst-EDO} is feasible via feedback generated by NN \eqref{syst-NN-nlf} with both depth and width infinite.

%\textcolor{blue}{Even if in practice, we will have to use networks with only a finite number of neurons and layers, let us notice that in our approach one does not restrict the size of the network based on the size of the training available set. The only limiting factors are the size of the computer used and the time available for computation. These motivating reasons were already mentioned in \cite{Neal2012bayesian,LeRoux2007continuous}, where the authors prove that NNs with infinite neurons yield implementable algorithm with interesting properties.}
% 

%\subsection{Preliminaries and assumptions}

We begin by introducing the following notation. Let $N:=\left\lfloor \ell/\delta\right\rfloor.$ Then, $N$ is the largest integer satisfying
$\ell-N\delta \geq 0.$ As will become apparent, the quantity $N$ naturally arises when expressing the boundary state $z(\tau,\ell)$ of \eqref{Neutral-NN}  in terms of the initial profile $z(\tau,0)$. This representation enables the output $u$ in \eqref{Neutral-NN} to be written explicitly as a function of the input $y$, which constitutes a key step in the analysis developed below.

Define the operator $\overline{W}=(\overline{W}^{1},\ldots,\overline{W}^{p}):\mathcal{X}\to\mathbb{R}^{p}$ and the operators $W_i:\mathcal{X}\to\mathcal{X}$ for each $i\in\{0,\ldots,N\}$, as follows. For any $\xi\in\mathcal{X}$,
\begin{align}
\overline{W}\xi&:=\int_0^1\overline{w}(\tau)\xi(\tau)d\tau,\label{Wl}\\
W_{i}\xi(\tau)&:=\int_0^1w(\tau,\nu,\ell-i\delta)\xi(\nu)d\nu, \ \forall \tau\in[0,1].\label{Ws}
\end{align}

We denote for compactness,
\begin{align}
L_N(\cdot):=L(\cdot,\ell-(N+1)\delta)\label{LN}
\end{align} and for all $i\in \{0, \ldots,N\},$
\begin{align}
\phi_{i}(\cdot):=\phi(\ell-i\delta,\cdot).\label{phi-s}
\end{align}

For a given $y\in\mathbb{R}^n,$ and any $i\in\{0,\ldots,N\},$ we denote by $v_i$ the function defined as for any $\tau\in [0,1],$
\begin{align}
v_{i}(\tau):=\int_0^1 w(\tau,\nu,\ell-i\delta)z(\nu,\ell-(i+1)\delta)d\nu,\label{v}
\end{align} where $z$ is given by \eqref{Neutral-NN}. Thus from \eqref{Neutral-NN} we may notice that for any $i\in \{0,\ldots,N-1\},$
\begin{align}
v_N=W_NL_N y, \quad v_i=W_i\phi_{i+1}(v_{i+1}).\label{vi}
\end{align}

According to these notations, the feedback law $u$ generated from \eqref{Neutral-NN} is
\begin{align}
u=
\overline{W}\phi_{0}
\bigl(
W_{0}\phi_{1}
(
W_{1}\cdots
\phi_{N}(W_{N}L_Ny)
\cdots
)
\bigr),
\label{u}
\end{align}
for any $y\in\mathbb{R}^{n}$. To handle the nonlinearities induced by the activation function $\phi_i,$ we recall the following sector condition introduced in \cite{LokoCDC2026}.

\begin{definition}[$W-$sector condition]\label{Def-QCs}
	Let $\underline{\nu}, \overline{\nu}, \nu^* \in \mathcal{X}$ and $\alpha,\beta \in \mathbb{R}$ 
	with $\nu^*\in \mathcal{I}(\underline{\nu},\overline{\nu})$. Let $W:\mathcal{X}\to\mathbb{R}$ be a continuous linear operator. A function $\varphi:\mathbb{R}\to\mathbb{R}$ is said to satisfy the \emph{$W-$offset sector condition} $[\alpha,\beta]$ around $\nu^*$ on $\mathcal{I}(\underline{\nu},\overline{\nu})$ if, for every $\nu\in \mathcal{I}(\underline{\nu},\overline{\nu})$,
	\begin{align}
	W(\Delta\varphi(\nu)-\alpha\Delta\nu)W(\beta\Delta\nu-\Delta\varphi(\nu))\geq 0 \label{ICS}
	\end{align} where $\Delta\varphi(\nu):=\varphi(\nu)-\varphi(\nu^*),$ and $\Delta \nu:=\nu-\nu^*.$
\end{definition}

When $\nu^*\equiv 0$, the above property is referred to simply as the \emph{$W-$sector condition}. For a vector-valued operator $W=(W^1,\ldots,W^p):\mathcal{X}\to\mathbb{R}^p$, the $W-$offset sector condition is said to hold if each component operator $W^i$ satisfies \eqref{ICS}. As shown in \cite{LokoCDC2026}, the $W-$sector condition extends the classical sector condition commonly used in the stability analysis of finite dimensional systems (see, e.g., \cite{Yin-Arcak2021-stability}, \cite{tarbouriech2006stability}).

The following assumption is imposed on the $\phi_i$ (see \eqref{phi-s}) in order to ensure stability.

\begin{assumption}\label{asssumption-sect}
	Let $y^*\in \mathbb{R}^n,$ and $v^*=(v^*_{0},\ldots,v^*_{N})^{\top}\in \mathcal{X}^{N+1}$ the corresponding input function as given by \eqref{v} and the DelayNet \eqref{Neutral-NN}. Let $\underline{v}_{N}, \overline{v}_{N}\in \mathcal{X}$ with $\underline{v}_{N}\leq \overline{v}_{N},$  $v^*_{N}=(\underline{v}_{N}+\overline{v}_{N})/2\in\mathcal{I}(\underline{v}_{N},\overline{v}_{N})$ and their corresponding bound $\underline{v}=(\underline{v}_{0},\ldots,\underline{v}_{N})^{\top}, \ \overline{v}=(\overline{v}_{0},\ldots,\overline{v}_{N}).$ Assume there exist vectors $\alpha_{\phi}=(\alpha_{0},\ldots,\alpha_{N})^{\top},$  $\beta_{\phi}=(\beta_{0},\ldots,\beta_{N})^{\top}\in \mathbb{R}^{N+1}$ with $\alpha_{i}\leq\beta_{i}$ such that $\phi_0$ satisfies the $\overline{W}-$offset sector $[\alpha_{0},\beta_0]$ around $v^*_0\in \mathcal{I}(\underline{v}_0,\overline{v}_0)$ and for any $i\in \{1,\ldots,N\},$ $\phi_{i}$ satisfies the $\overline{W} W_{0}\cdots W_{i-1}-$offset sector condition $[\alpha_{i},\beta_{i}]$ around the function $v^*_{i}$ on $\mathcal{I}(\underline{v}_{i},\overline{v}_{i}).$
\end{assumption}

This assumption can be satisfied by several usual activation functions such as: saturation maps, hyperbolic tangent, ReLU. The appropriate bounds on which it is possible can be determined as described in the following remark. 

\begin{remark}[Computation of the bounds]\label{rmk-bounds-vi}
	The computation of the bounds $\underline{v}$ and $\overline{v}$ on the input $v$ of activation function $\phi$ in Assumption~\ref{asssumption-sect} is performed following the procedures described in \cite{LokoCDC2026}. Roughly speaking, we start with functions $\underline{v}_N$ and $\overline{v}_N$ such that $v^*_{N}\in \mathcal{I}(\underline{v}_N,\overline{v}_N).$ Using the DelayNet \eqref{Neutral-NN} these bounds can be propagated through the network to obtain bounds $\mathcal{I}(\underline{z}_N,\overline{z}_N)$ for the output $z_N=\phi_N(v_N)$ which can be used to deduce bounds $ \mathcal{I}(\underline{v}_{N-1},\overline{v}_{N-1})$ of $v_{N-1}$ and so on. These bounds always contain the corresponding $v^*_{i}.$ By iterating this procedure, one can generate bounds $\underline{v},\overline{v}$ for $v.$ This means that, for a given $y\in \mathbb{R}^n,$ if the corresponding $v_N$ is such that $v_N\in \mathcal{I}(\underline{v}_N, \overline{v}_N),$ then by construction of $\underline{v}_i, \overline{v}_i,$ for any $i\in \{0,\ldots,N\},$
	the corresponding $v_i$ satisfies $v_i\in \mathcal{I}(\underline{v}_i,\overline{v}_i),$ i.e., $v\in\mathcal{I}(\underline{v},\overline{v}).$
\end{remark}

To facilitate the presentation of the stability results, we introduce the following notation. For all $i,k\in\{0,\ldots,N\}$,
\begin{align}
u_i^k:=\prod_{j=i}^{k}\alpha_j,\ \theta_i:=\beta_i-\alpha_i,\label{ui-thetai}
\end{align}  where $\alpha_i, \beta_i$ are given in Assumption~\ref{asssumption-sect}, with the conventions
\begin{align*}
u_0^{-1}=u_{-1}^0=u_1^0=u_{N+1}^N=1.
\end{align*}  For any $i\in \{0,\ldots,N\},$ we let $\lambda_i\in \mathbb{R}^p$ with $\lambda_i>0$ and we denote by $\Lambda_i\in \mathbb{R}^{p\times p},$ $\mathcal{K},K\in \mathbb{R}^{p\times n},$ the matrices
\begin{align}
\Lambda_i:=\text{diag}(\lambda_i), \ K:=\overline{W} W_0\cdots W_NL_N, \ \mathcal{K}:=u_0^{N}K\label{Lambdai-K-Kg}
\end{align}
and for a symmetric positive definite matrix $Q\in \mathbb{R}^{n\times n},$
\begin{align}
&M(\lambda,K,Q):=\left(u_{0}^{i-1}B^{\top}Q+\theta_i u_{i+1}^{N}\Lambda_i K\right)^{\top}_{0\leq i\leq N}\label{M}
\end{align}
and the symmetric matrix $T(\lambda):=(T_{ij}(\lambda))_{0\leq i,j\leq N}$ as
%{\small
%	\setlength{\arraycolsep}{3pt}
%	\renewcommand{\arraystretch}{0.95}
%\scriptsize
\begin{align}
T_{ij}(\lambda):=\begin{cases}
-2\Lambda_i, \ 0\leq i=j\leq N,\\ \\
\theta_i u_{i+1}^{j-1}\Lambda_i, \ 0\leq i<j\leq N,\\ \\
\theta_j u_{j+1}^{i-1}\Lambda_j, \ 0\leq j<i\leq N.
\end{cases}\label{T}
\end{align}
 %}

 \subsection{Stability and ROA approximations}
 The following theorem provides LMI conditions under which the exponential stability of the closed-loop system \eqref{syst-EDO}-\eqref{u} without disturbance, is achieved.
 
\begin{theorem}[Stability of \eqref{syst-EDO} using DelayNet \eqref{Neutral-NN} ]\label{Th1-DelayNN-local-ODE}
	Consider the system \eqref{syst-EDO} with $d\equiv 0$ and with equilibrium point $(y^*,u^*)$. Assume that DelayNet \eqref{Neutral-NN} satisfies Assumption~\ref{Assump-continuity}, Assumption~\ref{L0ini} and Assumption~\ref{asssumption-sect} with $y^*.$ If there exist a symmetric matrix $Q\in\mathbb{R}^{n\times n}$ with $Q\succ 0$ and vectors $\lambda_i\in\mathbb{R}^{p}$ with $\lambda_i>0$ such that
	\begin{eqnarray}
	\begin{bmatrix}
	(A+B\mathcal{K})^{\top}Q+Q(A+B\mathcal{K})  &\star\\
	M(\lambda,K,Q)  &T(\lambda)
	\end{bmatrix}&\prec 0,\label{main-cond-EDO}\\
	\forall \tau\in [0,1], \quad \begin{bmatrix}
	(\overline{v}_N(\tau)-v^*_{N}(\tau))^2\ &\star\\
	(W_NL_N(\tau))^{\top}\ &Q
	\end{bmatrix}&\succeq 0, \label{assump-ode}
	\end{eqnarray}
	then the closed-loop system \eqref{syst-EDO}-\eqref{u} is locally exponentially stable around $y^*.$ In particular, the set $\varPi_1(Q,y^*)$ is included in the region of attraction.
\end{theorem}
We make the following observations:

	$\bullet$ Theorem~\ref{Th1-DelayNN-local-ODE} extends the results in \cite{LokoCDC2026,Yin-Arcak2021-stability} as the feedback law is computed from the DelayNet \eqref{Neutral-NN} which includes an infinite number of layers and infinite number of neurons. Its proof is given in Section~\ref{Sec-Proof-Th1-Delay}.
	
	$\bullet$ Theorem~\ref{Th1-DelayNN-local-ODE} provides only a local stabilization result. This limitation stems from the fact that the sector condition in Assumption~\ref{asssumption-sect} is imposed only on the limited set $\mathcal{I}(\underline{v},\overline{v})$. Global stabilization can also be achieved by requiring the $W$-sector condition to hold for every $v\in\mathcal{X}$. However, this constitutes a more restrictive assumption. We believe that this global sector condition comes for free when the size of the NN increases. This is consistent with the result in \cite{Teel1992global}, which shows that it suffices to consider $n/2$ or $(n+1)/2$ nested bounded functions to globally stabilize a chain of $n$ integrators. Moreover, \cite{LokoCDC2026} illustrates that increasing the size of the NN helps enlarge the region of attraction.
	
	$\bullet$ The condition \eqref{main-cond-EDO} is a finite-dimensional LMI and can therefore be readily verified using standard numerical optimization toolboxes, such as the SDPT3 solver in MATLAB. Conditions of a similar nature have already been considered in \cite{tarbouriech2006stability,tarbouriech20052} for nested saturated controllers. By adopting a  NN framework, the present approach extends these results to a broader class of nonlinear controllers.
	
	$\bullet$ In contrast, condition \eqref{assump-ode} is an infinite-dimensional LMI, since it is required to hold for every $\tau\in[0,1]$. This is the price to pay for considering the more general DelayNet \eqref{Neutral-NN} instead of the NN \eqref{syst-NN-nlf}. Nevertheless, condition \eqref{assump-ode} can be verified numerically through discretization. More precisely, in practice, and in view of Remark~\ref{Remark-construction}, condition \eqref{assump-ode} can be replaced by the following LMIs, required to hold for all $j\in\{1,\ldots,n_0\}:$ 
		\begin{align} 
		 \begin{bmatrix} (\overline{v}_N((j-1)\eta)-v^*_{N}((j-1)\eta))^2 & \star\\ (W_NL_N((j-1)\eta))^{\top} & Q 
		\end{bmatrix}\succeq 0,\label{assump-ode-discrete} 
		\end{align} where $\eta>0$ is chosen sufficiently small. Thus, as a direct consequence of Theorem~\ref{Th1-DelayNN-local-ODE} and \cite{Yin-Arcak2021-stability}, we obtain the following result.
	\begin{corollary}\label{Cor-stab}
		Consider the system \eqref{syst-EDO} with $d\equiv 0$ and with equilibrium point $(y^*,u^*)$. Assume that DelayNet \eqref{Neutral-NN} satisfies Assumption~\ref{Assump-continuity},  Assumption~\ref{L0ini} and Assumption~\ref{asssumption-sect} with $y^*.$ Assume also that there exist a symmetric matrix $Q\in\mathbb{R}^{n\times n}$ with $Q\succ 0,$ and $\lambda_i\in\mathbb{R}^{p}$ with $\lambda_i>0$ such that the LMIs \eqref{main-cond-EDO} and \eqref{assump-ode-discrete} hold. Then, there exist $n_0,\bar{\ell}\in\mathbb{N}^*$ (possibly large), matrices $\mathcal{L}_0, \mathcal{W}_{\bar{\ell}+1}, \mathcal{W}_i$ and functions $\Psi_i$ (which can be explicitly computed via Remark~\ref{Remark-construction}) such that the system \eqref{syst-EDO} with $d\equiv 0$ in closed-loop with
		\begin{align}
		u=\mathcal{W}_{\bar{\ell}+1}(\Psi_{\ell}(W_{\ell}\Psi_{\ell-1}\cdots\Psi_1(\mathcal{L}_0 y)\cdots)),\label{u-fini}
		\end{align} is exponentially stable with ROA containing $\varPi_1(Q,y^*).$ 
	\end{corollary}

Additionally to the stability stated by this result, it notably  provides an existence of a NN \eqref{syst-NN-nlf} from \eqref{Neutral-NN}. In view of Remark~\ref{Remark-construction}, such a discrete NN  \eqref{syst-NN-nlf} can be explicitly constructed, and is not unique since $\varepsilon$ is arbitrary. We should be careful in the selection of $\varepsilon$ in order to make closer as we want \eqref{u-fini} to \eqref{u}. This implies that $n_0$ and $\bar{\ell}$ should be very large. Moreover, only the finite-dimensional LMI \eqref{assump-ode-discrete} has to be verified, and not \eqref{assump-ode}.

\subsection{Robustness analysis}

In this section, we investigate the robustness analysis of the system \eqref{syst-EDO} when the disturbance $d$ is not identically zero, but satisfies a prescribed $L^2-$norm bound. We establish a local exp-ISS property for the closed-loop system when the control law is implemented through the DelayNet \eqref{Neutral-NN}. The proof is given in Section~\ref{Sec-Proof-Th-stab-rob}.

\begin{theorem}[Exp-ISS of \eqref{syst-EDO} using DelayNet \eqref{Neutral-NN}]\label{Th-stab-rob}
	Consider the system \eqref{syst-EDO} with equilibrium $(y^*, u^*,d^*)$ and assume that there exists $d_0>0$ such that
	\begin{align}
	\|d-d^*\|_{L^2(0,\infty)}\leq d_0.\label{d-bound}
	\end{align} 
	Assume that the  DelayNet \eqref{Neutral-NN} satisfies Assumption~\ref{Assump-continuity}, Assumption~\ref{L0ini} and Assumption~\ref{asssumption-sect}.
	If there exist a symmetric matrix $Q\in \mathbb{R}^{n\times n}$ with $Q\succ0,$ vectors $\lambda_i\in \mathbb{R}^{p}$,  with $\lambda_i>0,$ and constants $\gamma>0, r>\gamma d_0,$ such that
	\begin{align}
	\begin{bmatrix}
	(A+B\mathcal{K})^{\top}Q+Q(A+B\mathcal{K})  &\star &\star\\
	M(\lambda,K,Q)  &T(\lambda) &\star\\
	B_d^{\top}Q &0 &-\gamma I_{m}
	\end{bmatrix}&\prec 0\label{main-cond-EDO-rob}\\
	\forall \tau\in [0,1],\quad \begin{bmatrix}
	(\overline{v}_N(\tau)-v^*_{N}(\tau))^2\ &\star\\
	(W_NL_N(\tau))^{\top}\ &\frac{1}{r}Q
	\end{bmatrix}&\succeq 0, \label{assump-ode-rob}
	\end{align}
	then the closed-loop system \eqref{syst-EDO}-\eqref{u} is locally exponentially input-to-state stable around $y^*$ i.e there exists $k,\sigma>0$ $\tilde{\gamma}=\gamma/\lambda_{\min(Q)},$ such that for any  $y(0)\in \varPi_{r-\gamma d_0}(Q,y^*),$  any $t\geq 0$
	\begin{align}
	\|y(t)-y^*\|\leq k\|y(0)-y^*\|e^{-\sigma t}+\tilde{\gamma}^{1/2}\|d-d^*\|_{L^2}.\label{exp-ISS-est}
	\end{align}
\end{theorem} 

It is readily seen that Theorem~\ref{Th-stab-rob} reduces to Theorem~\ref{Th1-DelayNN-local-ODE} in the disturbance-free case $d=d^*=0.$ Furthermore, estimate \eqref{exp-ISS-est} shows that, when $\gamma$ is sufficiently small, the effect of the disturbance on the state trajectory remains limited. Indeed, the ultimate bound $\tilde{\gamma}^{1/2}\|d-d^*\|_{L^2}$ becomes small, implying that solutions remain arbitrarily close to the equilibrium $y^*$ as $t\to\infty.$ At the same time, the admissible set of initial conditions, $\varPi_{r-\gamma d_0}(Q,y^*),$ increases as $\gamma$ decreases, since $r-\gamma d_0$ becomes larger. Therefore, a smaller value of $\gamma$ simultaneously improves the robustness of the closed-loop system with respect to disturbances and enlarges the estimated ROA. For this reason, when solving the LMIs \eqref{main-cond-EDO-rob} and \eqref{assump-ode-rob}, it is natural to consider the optimization problem
$\underset{\text{s.t. }\eqref{main-cond-EDO-rob},\eqref{assump-ode-rob}}{\min}\gamma.$

\section{Illustrative example}\label{Sec-illus}
To illustrate the applicability of Theorem~\ref{Th1-DelayNN-local-ODE}, we consider the vehicle lateral dynamics model studied in \cite{Alleyne1997comparison,Yin-Arcak2021-stability}, given by
\begin{align}
\begin{bmatrix}
\dot{e}\\
\ddot{e}\\
\dot{e}_{\theta}\\
\ddot{e}_{\theta}
\end{bmatrix}\hspace{-1ex}&=\hspace{-1ex}\begin{bmatrix}
0 &1 &0 &0\\
0 &\frac{C_{\alpha f}+C_{\alpha r}}{m U} &-\frac{C_{\alpha f}+C_{\alpha r}}{m} &\frac{a C_{\alpha f}-bC_{\alpha r}}{m U}\\
0 &0 &0 &1\\
0 &\frac{aC_{\alpha f}-bC_{\alpha r}}{I_z U} &-\frac{aC_{\alpha f}-bC_{\alpha r}}{I_z} &\frac{a^2C_{\alpha f}+b^2C_{\alpha r}}{I_z U}
\end{bmatrix}\hspace{-1ex}\begin{bmatrix}
e\\
\dot{e}\\
e_{\theta}\\
\dot{e}_{\theta}
\end{bmatrix}+\begin{bmatrix}
0\\
-\frac{C_{\alpha f}}{m}\\
0\\
-\frac{a C_{\alpha f}}{I_z}
\end{bmatrix}u +\begin{bmatrix}
0\\
\frac{a C_{\alpha f}-bC_{\alpha r}}{m}-U^2\\
0\\
\frac{a^2 C_{\alpha f}+b^2C_{\alpha r}}{I_z}
\end{bmatrix}c\label{syst-vehicle}
\end{align} where $e$ is the perpendicular distance to the lane edge and $e_{\theta}$ is the angle between the tangent to the straight section of the road and the projection of the vehicle's longitudinal axis. Defining the state vector as $y=(e, \dot{e},e_{\theta},\dot{e}_{\theta})^{\top}$, the control input $u$ corresponds to the steering angle of the front wheel, while the disturbance $c$ denotes the road curvature (chosen here to be $0$). Following \cite{Yin-Arcak2021-stability}, we consider the parameter values, $U=28$ m/s, $C_{\alpha f}=-1.232\times 10^5$ N/rad,  $C_{\alpha r}= -1.042\times 10^{5}$ N/rad, $m=1.67\times 10^3$ kg, $I_z=2.1\times 10^3$ kg/m$^2$, $a=0.99$ m and $b=1.7$ m. 
%where $U$ is the longitudinal velocity, $C_{\alpha f}$ and $C_{\alpha r}$ are the front and rear cornering stiffness coefficients, respectively, $m$ is the vehicle mass, $I_z$ is the moment of inertia, and $a$ and $b$ denote the distances from the vehicle center of gravity to the front and rear axles. 

In \cite{Yin-Arcak2021-stability}, the control policy is represented by a NN \eqref{syst-NN-nlf} trained using a policy-gradient method, consisting of two hidden layers with 32 neurons and $\tanh$ activation functions. Here, we employ the DelayNet \eqref{Neutral-NN}. Consequently, no explicit specification of the number of layers and neurons is required. We choose $\delta=1/2,$ $\ell=\frac{7}{6},$ which implies $N=2.$ We also consider $K=-(0.1166, 0.6243, 0.6490, 0.5674)$ as in \cite{Yin-Arcak2021-stability} in order to make a fair comparison.  For that aim, we choose the following parameters: for all $\tau,\nu\in [0,1],$ $s\in [0,\ell],$ 
\begin{align*}
L(\tau,s)=\frac{\tau}{s_0} \sin(\frac{\pi}{\delta}s)K; \ w(\tau,\nu,s)=\tau\nu;\ \overline{w}(\tau)=-54.
\end{align*} where $s_0=\sin(2\pi/3)$ and we set 
\begin{align*}
  \phi(s,\cdot):=\max\{-1,\min\{1,s(\cdot)\}\}, \ s\in [0,\ell].
\end{align*} 
A straightforward computation shows that Assumption~\ref{Assump-continuity}, Assumption~\ref{L0ini} and Assumption~\ref{asssumption-sect} are satisfied with $\alpha_0=1.1,$ $\alpha_1=0.6,$ $\alpha_2=1/6,$ $\beta_0=2,$ $\beta_1=2,$ $\beta_2=5/12$ with $\underline{v}_2=-1,$ $\overline{v}_2=1.$ We have $\mathcal{K}=0.11\times K.$  
Using Matlab SDPT3 solver, we solve \eqref{main-cond-EDO} and \eqref{assump-ode} and we obtain with $\lambda_0=220,$ $\lambda_1=310,$ $\lambda_2=300.15$  that $\text{det}(Q^{-1})=1.07\times 10^{7}$
%\begin{align*}
%Q=\begin{bmatrix}
%0.0003 &0.0004 &0.0148 &0.0005\\
%0.0004 &0.0023 &-0.0077 &0.0019\\
%0.0148 &-0.0077 &2.5651 &0.0208\\
%0.0005 &0.0019 &0.0208 &0.0020
%\end{bmatrix}.
%\end{align*}
%It is readily verified that $\det(Q^{-1}) = 7.01\times 10^{9},$
which is significantly larger than the values $3.2\times 10^{5}$ and $1.1\times 10^{6}$ obtained in \cite{Yin-Arcak2021-stability} when using IQCs and off-by-one IQCs, respectively. Since the volume of the ROA $\varPi_1(Q,0)$ is proportional to $\det(Q^{-1})^{1/2}$, our proposed approach yields a substantially larger estimate of the region of attraction and is therefore less conservative than the methods considered in \cite{Yin-Arcak2021-stability}. A summary of this comparison is provided in Table~\ref{tab:comparison}. This improvement is mainly due to the fact that we consider small $\delta$ (implying larger $N$). A similar analysis was already provided in \cite{LokoCDC2026} when it is shown that increasing the number of layer in the NN adds more degree of freedom in the LMIs \eqref{main-cond-EDO}, \eqref{assump-ode} and helps to exhibit an optimal matrix $Q.$  

\begin{table}[t]
	\caption{Comparison of the optimal $Q$ when using different NNs}
	\label{tab:comparison}
	\centering
	\begin{tabular}{lll}
		\toprule
		\textbf{Neural Networks} & \textbf{Method} & $\mathrm{det}(Q^{-1})$ \\
		\midrule
		NN \eqref{syst-NN-nlf}
		& IQCs \cite{Yin-Arcak2021-stability}
		& $3.2\times 10^{5}$  \\
		
		NN \eqref{syst-NN-nlf}
		& IQCs \& off-by-one \cite{Lessard2016analysis,Yin-Arcak2021-stability}
		& $1.1\times 10^{6}$ \\
		
		DelayNet \eqref{Neutral-NN}
		& $W-$sector (Theorem~\ref{Th1-DelayNN-local-ODE})
		& $1.07\times 10^{7}$ \\
		\bottomrule
	\end{tabular}
\end{table}

\begin{figure}
	\centering
	\includegraphics[width=1\linewidth]{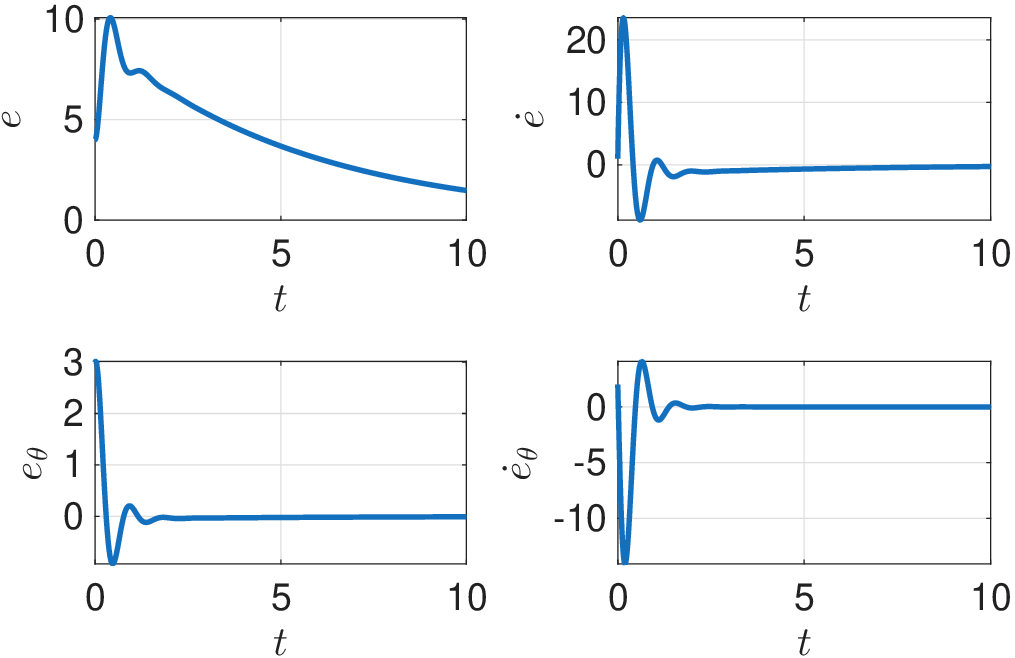}
	\caption{Solution of the vehicle closed-loop \eqref{syst-vehicle}-\eqref{u-vehicle}, $y(0)=4,1,3,2$}
	\label{fig:plotvehicle1}
\end{figure}

The following result gives the stabilization of the vehicle lateral dynamics model via the DelayNet controller \eqref{u}. The plots are provided in Fig.~\ref{fig:plotvehicle1} for $y(0)=(4,1,3,2).$ 

\begin{proposition}[Stability of the vehicle model \eqref{syst-vehicle}]\label{Prop-ex}
	The origin of \eqref{syst-vehicle} is locally exponentially stable with the feedback
	\begin{align}
	u&=-54\int_0^1\text{sat}_{\frac{7}{6}}\bigg(r\int_0^1 \tau \text{sat}_{\frac{2}{3}}\left(\tau\int_0^1\text{sat}_{\frac{1}{6}}\left(-\frac{\nu}{3}Ky\right)\nu d\nu\right)d\tau\bigg)dr,\label{u-vehicle}
	\end{align}
	where $\text{sat}_i(\cdot)=\max\{-1,\min\{1,i(\cdot)\}\}.$ Moreover, the region of attraction contains $\varPi_1(Q,0).$
\end{proposition}

Beyond the stability result obtained in Proposition~\ref{Prop-ex}, a discrete NN of the form \eqref{syst-NN-nlf} can be constructed using Remark~\ref{Remark-construction}. More precisely, with $\delta=1/2,$ $\ell=\frac{7}{6},$ we have $\bar{\ell}=3,$ and by selecting for instance $\eta=1/31,$ we have $n_0=32,$ with for any $j\in \{1,\ldots,32\},$
\begin{align*}
\mathcal{L}_0^j:=-(j-1)K/31,\  \mathcal{W}_{4}^j=-54.
\end{align*} 
Similarly, for any $i\in \{1,\ldots,3\},$ $j,k\in \{1,\ldots,32\},$  we get
	\begin{align*}
	\mathcal{W}_i^{jk}&:=[(j-1)(k-1)]/(31)^2, \\ \Psi_i(\cdot)&:=\text{sat}_{\frac{(i-1)}{2}}(\cdot)
	\end{align*} 
Invoking Proposition~\ref{Prop-alter}, there exists $\varepsilon>0,$ such that for any $y\in \varPi_1(Q,0),$
\begin{align*}
\|\mathcal{U}-u\|\leq \varepsilon,
\end{align*}  where $u$ is given by \eqref{u-vehicle} and
\begin{align}
\mathcal{U}=\mathcal{W}_{4}\Psi_{3}(\mathcal{W}_{3}\Psi_2(\mathcal{W}_{2}\Psi_1(\mathcal{W}_{1}\mathcal{L}_0y))).\label{Uvehice}
\end{align}
In particular, if $\varepsilon$ is small enough, \eqref{Uvehice} stabilizes the vehicle system \eqref{syst-vehicle}.

 \section{Proofs of Theorem~\ref{Th1-DelayNN-local-ODE} and Theorem~\ref{Th-stab-rob}}\label{Sec-Proof}
 \subsection{Proof of Theorem~\ref{Th1-DelayNN-local-ODE}}\label{Sec-Proof-Th1-Delay}
 We consider the following Lyapunov function
 \begin{align*}
 V(y):=(y-y^*)^{\top}Q(y-y^*), \quad \forall y\in \mathbb{R}^n.
 \end{align*}
 We have by using \eqref{syst-EDO} with $d\equiv0$ and the fact that $(y^*,u^*)$ is an equilibrium point, that
 \begin{align}
 \dot{V}=\begin{bmatrix}
 y-y^*\\
 u-u^*
 \end{bmatrix}^{\top}\begin{bmatrix}
 A^{\top}Q+QA\ &QB\\
 B^{\top}Q\ &0
 \end{bmatrix}\begin{bmatrix}
 y-y^*\\
 u-u^*
 \end{bmatrix}.\label{DotV}
 \end{align}
 Let us now express  $u-u^*$ in terms of $y-y^*.$ For that, we define for any $i\in\{0,\ldots,N\},$ the shifted activation function
 \begin{align}
 \tilde{\phi}_i:=\phi_i-\alpha_i I_d\label{tphi}
 \end{align} where $\phi_i$ is defined in \eqref{phi-s} and for any $y\in \mathbb{R}^n,$  $J_0(y):= \overline{W}\tilde{\phi}_0(v_0),$
 \begin{align}
  J_i(y):=\overline{W} W_0\cdots  W_{i-1}\tilde\phi_i(v_i),\ i\in\{1, \ldots,N\} \label{Ji}
 \end{align} where $v_i=W_i\phi_{i+1}(v_{i+1})$ is given by \eqref{v}. The following claim holds. Its proof is given in Section~\ref{Proof-claim-u} below.
 \begin{claim}\label{Claim-u}
 	For any $y\in \mathbb{R}^n,$ the control input $u$ obtained from \eqref{Neutral-NN} (i.e, \eqref{u}) is given by
 	\begin{align}
 	u(y)=\mathcal{K}y+\sum_{i=0}^{N}u_0^{i-1} J_i(y),\label{udetail}
 	\end{align} where $u_i^k$ is defined in \eqref{ui-thetai}, $\mathcal{K}$ in \eqref{Lambdai-K-Kg},  and $J_i$ in \eqref{Ji}. 
 \end{claim}
 
 Using Claim \ref{Claim-u}, we have
 \begin{align*}
 u-u^*=\mathcal{K}(y-y^*)+\displaystyle\sum_{i=0}^{N}u_{0}^{i-1} (J_i(y)-J_i(y^*)),
 \end{align*} and from \eqref{DotV}, we get
 \begin{align*}
 \dot{V}(y)=\begin{bmatrix}
 \Delta y\\
 \Delta J
 \end{bmatrix}^{\top}\begin{bmatrix}
 (A+B\mathcal{K})^{\top}Q+Q(A+B\mathcal{K}) &\star\\
 M_0(Q) &0
 \end{bmatrix}
 \begin{bmatrix}
 \Delta y\\
 \Delta J
 \end{bmatrix}
 \end{align*} where for any $y\in \mathbb{R}^n,$
 \begin{align}
 \Delta y&:=y-y^*\label{deltax}\\
 \Delta J&:=((J_i(y)-J_i(y^*)))^{\top}_{0\leq i\leq N},\label{deltaJ}\\
 M_0(Q)&:=\left(
 u_0^{i-1}B^{\top}Q\right)_{0\leq i\leq N}^{\top}.\label{M00}
 \end{align}
 For brevity, we define
 \begin{equation}
 G(y):=\left(
 \Delta y,
 \Delta J
 \right)^{\top},\quad \forall y\in \mathbb{R}^n\label{Yx}
 \end{equation} and we have
 \begin{align*}
 \dot{V}(y)=G^{\top}(y)\begin{bmatrix}
 (A+B\mathcal{K})^{\top}Q+Q(A+B\mathcal{K}) &\star\\
 M_0(Q) &0
 \end{bmatrix}G(y).
 \end{align*}
 Adding and subtracting $M(\lambda,K,Q)$ and $T(\lambda)$ gives
 \begin{align*}
 \dot{V}(y)=G^{\top}(y)\begin{bmatrix}
 (A+B\mathcal{K})^{\top}Q+Q(A+B\mathcal{K}) &\star\\
 M(\lambda,K,Q) &T(\lambda)
 \end{bmatrix}G(y)
 -\mathcal{S}(y),
 \end{align*}
 where, for any $y\in \mathbb{R}^n,$
 \begin{align}
 \mathcal{S}(y):=G^{\top}(y)\begin{bmatrix}
 0 &\star\\
 M(\lambda,K,Q)-M_0(Q) &T(\lambda)
 \end{bmatrix}G(y).\label{S}
 \end{align} 
% It follows that for any $y\in \mathbb{R}^n,$
% \begin{align*}
% \dot{V}(y)=G(y)^{\top}\begin{bmatrix}
% (A+B\mathcal{K})^{\top}Q+Q(A+B\mathcal{K}) &\star\\
% M(\lambda,K,Q) &T(\lambda)
% \end{bmatrix}G(y)\\
% -\mathcal{S}(y).
% \end{align*}
 Thus, thanks to the LMI \eqref{main-cond-EDO}, there exists $\varepsilon>0$ such that
 \begin{align*}
 \dot{V}(y)\leq-\varepsilon\|G(y)\|^2-\mathcal{S}(y).
 \end{align*}
 This with \eqref{deltax} and \eqref{Yx} ensures that for any $y\in \mathbb{R}^n,$
 \begin{align}
 \dot{V}(y)\leq -\varepsilon\|y-y^*\|^2-\mathcal{S}(y).\label{VpxS}
 \end{align}
 Let us now determine the set of $y$ for which $\mathcal{S}(y)$ is non-negative. We first notice the following claim, whose proof is provided in Section~\ref{Sec-Proof-Claim-S}.
 
 \begin{claim}\label{Claim-S}
 	For any $y\in \mathbb{R}^n,$ $\mathcal{S}(y)$ can be rewritten as
 	\begin{align*}
 	\mathcal{S}(y)=&2\sum_{k=1}^{p}\lambda_0^k\bigg(\overline{W}^k(\Delta\phi_0(v_0)-\alpha_0\Delta v_0) \times\overline{W}^k(\beta_0\Delta v_0-\Delta\phi_0(v_0))\bigg)\\
 	&+2\sum_{i=1}^{N}\sum_{k=1}^{p}\lambda_i^k\bigg(\overline{W}^k W_{0}\cdots  W_{i-1}(\Delta\phi_i(v_i)-\alpha_i\Delta v_i) \times\overline{W}^k W_0\cdots W_{i-1}(\beta_i\Delta v_i-\Delta\phi_i(v_i))\bigg),
 	\end{align*} where $\lambda_i=(\lambda_i^1,\ldots,\lambda_i^p)^{\top}$ and $\overline{W}=(\overline{W}^1,\ldots,\overline{W}^p)^{\top}.$
 \end{claim}

 From Assumption \ref{asssumption-sect}, $\phi_0$ satisfies the $\overline{W}-$sector condition $[\alpha_0,\beta_0]$ around $v_{0}^*\in \mathcal{I}(\underline{v}_0,\overline{v}_0)$ and for any $i\in \{1,\ldots,N\},$ $\phi_i$ satisfies the $\overline{W} W_0\cdots W_{i-1}-$sector condition $[\alpha_i,\beta_i]$ around $v_{i}^*\in \mathcal{I}(\underline{v}_i,\overline{v}_i).$ Then for any $v_i\in \mathcal{I}(\underline{v}_i,\overline{v}_i)$ and $k\in\{1,\ldots,p\}$
 \begin{align*}
  \overline{W}^k(\Delta\phi_0(v_0)-\alpha_0\Delta v_0)\overline{W}^k(\beta_0\Delta v_0 -\Delta\phi_0(v_0))\geq 0,
 \end{align*} and for any $i\in \{1,\ldots,N\},$
 \begin{align*}
 \overline{W}^k &W_0\cdots W_{i-1}(\Delta\phi_i(v_i)-\alpha_i\Delta v_i)\times \overline{W}^k W_0\cdots W_{i-1}(\beta_i\Delta v_i -\Delta\phi_i(v_i))\geq 0.
 \end{align*}
 Combining this with Claim \ref{Claim-S} and the fact that $\lambda_i>0$ yields
 \begin{align*}
 \mathcal{S}(y)\geq 0, \quad \forall v_i\in \mathcal{I}(\underline{v}_i,\overline{v}_i), \ i\in \{0,\ldots,N\}.
 \end{align*} 
 In other words, we have
 \begin{align}
 \mathcal{S}(y)\geq 0, \quad \forall y\in \{y\in \mathbb{R}^n,\ v\in\mathcal{I} (\underline{v},\overline{v})\}.\label{whar}
 \end{align} 
 Using assumption \eqref{assump-ode} and the Schur complement, we have, for all $\tau\in [0,1]$ that
 \begin{align*}
 W_NL_N(\tau)Q^{-1}(W_NL_N(\tau))^{\top}\leq (\overline{v}_N(\tau)-v_{N}^*(\tau))^2.
 \end{align*}
 This allows to apply \cite[Lemma 1]{Hindi1998analysis} to get that for all $\tau\in [0,1]$
 \begin{align*}
 \varPi_1(Q,y^*)\subseteq \left\{y:-\Delta\overline{v}_N(\tau)\leq W_NL_N(\tau)\Delta y\leq \Delta \overline{v}_N(\tau)\right\},
 \end{align*}
 where $\Delta v_i=v_i-v_{i}^*.$ Since, for all $\tau\in[0,1],$ $W_NL_N(\tau)\Delta y=\Delta v_N(\tau)$ (see \eqref{vi}, \eqref{deltax}), we obtain
 \begin{align*}
 \varPi_1(Q,y^*)\subseteq \left\{y:-\Delta\overline{v}_N\leq \Delta v_N\leq \Delta \overline{v}_N\right\}.
 \end{align*} 
 Using the fact that  by assumption $\underline{v}_N:=2v_{N}^*-\overline{v}_N$, we get
 \begin{align*}
 \varPi_1(Q,y^*)\subseteq \{y\in \mathbb{R}^n:\ \underline{v}_N\leq v_N\leq \overline{v}_N\}.
 \end{align*}
 Combining with Remark~\ref{rmk-bounds-vi}, this ensures that for any $y\in \varPi_1(Q,y^*),$ the corresponding $v$ is such that $v\in \mathcal{I}(\underline{v},\overline{v}).$ Hence from \eqref{whar},  $\mathcal{S}(y)\geq 0,$ for any $y\in \varPi_1(Q,y^*).$ 
 
 Therefore, \eqref{VpxS} ensures that 
 \begin{align}
 \dot{V}(y)\leq -\varepsilon\|y-y^*\|^2, \quad \forall y\in \varPi_1(Q,y^*).\label{Vpbf}
 \end{align} 
 We consider the following claim stated for instance in \cite{LokoCDC2026}.
 
 \begin{claim}\label{claim-edo}
 	The set $\varPi_1(Q,y^*)$ is forward invariant, i.e., $y(0)\in \varPi_1(Q,y^*),$ implies that $y(t)\in \varPi_1(Q,y^*)$ for any $t\geq 0.$
 \end{claim}

 Using this claim, we conclude that
 \begin{align*}
 \dot{V}(y)\leq -\varepsilon\|y-y^*\|^2, \quad \forall y(0)\in \varPi_1(Q,y^*).
 \end{align*} 
 Therefore, the local exponential stability of $y^*$ follows by Lyapunov arguments (applying for instance \cite[Theorem 4.1]{Khalil2002-Nonlinear}). Moreover, the ROA contains $\varPi_1(Q,y^*).$
 
 \subsubsection{Proof of Claim~\ref{Claim-u}}\label{Proof-claim-u}
 Let $y\in \mathbb{R}^n.$ By virtue of \eqref{v},
 \begin{align*}
 v_0=W_{0}\phi_{1}(\ldots W_{N-1}\phi_{N}(W_NL_Ny)\ldots).
 \end{align*}
 Then, in view of \eqref{u} we have
 \begin{align}
 u(y)=\overline{W}\phi_0(v_0).\label{u-prel}
 \end{align}
 From \eqref{tphi}, it holds that $\phi_i(v_i)=\tilde{\phi}_i(v_i)+\alpha_iv_i$
  and noticing that from \eqref{v}, $v_0=W_0\phi_1(v_1),$ we have
 \begin{align*}
 \phi_{0}(v_0)&=\tilde{\phi}_0(v_0)+\alpha_0W_0\phi_1(v_1)\\
 &=\tilde{\phi}_0(v_0)+\alpha_0W_0\tilde\phi_1(v_1)+\alpha_0\alpha_1W_0v_1.
 \end{align*}
 Similarly, since $v_{1}=W_1\phi_2(v_2),$ we get
 \begin{align*}
 \phi_{0}(v_0)&=\tilde{\phi}_0(v_0)+\alpha_0W_0\tilde\phi_1(v_1)+\alpha_0\alpha_1W_0W_1\phi_2(v_2)\\
 &=\tilde{\phi}_0(v_0)+\alpha_0W_0\tilde\phi_1(v_1)+\alpha_0\alpha_1W_0W_1\tilde\phi_2(v_2)+\alpha_0\alpha_1\alpha_2W_0W_1 v_2.
 \end{align*}
 Thus, by iteration we obtain (since from \eqref{v}, $v_{i}=W_{i}\phi_{i+1}(v_{i+1})$ and $v_N=W_NL_Ny$),
 \begin{align*}
 \phi_{0}(v_0)=&\left(\prod_{i=0}^{N}\alpha_i\right)W_{0}\cdots W_NL_Ny+\tilde{\phi}_{0}(v_{0})+\sum_{i=1}^{N}\left(\prod_{j=0}^{i-1}\alpha_{j}\right)W_{0}\cdots W_{i-1}\tilde{\phi}_{i}(v_i).
 \end{align*} 
 The conclusion follows from \eqref{ui-thetai}, \eqref{Lambdai-K-Kg}, \eqref{Ji} and \eqref{u-prel}.
% u(y)=\overline{W}\phi_{0}(v_0)&=\mathcal{K}y\\
% &+\overline{W}\tilde{\phi}_{0}(v_{0})+\sum_{i=1}^{N}u_0^{i-1}J_i(y).
% \end{align*}   .
 %   \begin{equation*}
 %   u=\mathcal{K}x+\sum_{i=1}^{\ell}u_{i+1}^{\ell} J_i(x).
 %   \end{equation*}
 
 \subsubsection{Proof of Claim \ref{Claim-S}}\label{Sec-Proof-Claim-S}
 
 In view of \eqref{Yx} and \eqref{S} we have
 \begin{align}
 \mathcal{S}(y)=&2\Delta J^{\top}(M(\lambda,K,Q)-M_0(Q))\Delta y+\Delta J^{\top}T(\lambda)\Delta J.\label{S-ambl}
 \end{align}
 Using \eqref{T} and \eqref{deltaJ}, it holds that
 \begin{align}
 \Delta J^{\top}T(\lambda)\Delta J=\sum_{i=0}^{N}\bigg(-2\Delta J_i^{\top}(y)\Lambda_i\Delta J_i(y)
 +2\theta_i\Delta J_i^{\top}(y)\Lambda_i\sum_{j=i+1}^{N} u_{i+1}^{j-1}\Delta J_j(y)\bigg),\label{S2}
 \end{align} where $\Delta J_i:=J_i(y)-J_i(y^*).$
 Using \eqref{M} and \eqref{M00}, we get
 \begin{align*}
 M(\lambda,K,Q)-M_0(Q)=\begin{bmatrix}
 \theta_0u_1^N\Lambda_0K,
 \ldots,
 \theta_{N} u_{N+1}^{N}\Lambda_{N}K
 \end{bmatrix}^{\top}.
 \end{align*}
 Then, replacing $\Delta J$ by \eqref{deltaJ} ensures that
 \begin{align*}
 &\Delta J^{\top}(M(\lambda,K,Q)-M_0(Q))\Delta y=\sum_{i=0}^{N}\theta_i u_{i+1}^{N}\Delta J_i^{\top}(y)\Lambda_i K\Delta y.
 \end{align*}  
 Combining this with \eqref{S2} yields from \eqref{S-ambl},
 \begin{align}
 \mathcal{S}(y)=&2\sum_{i=0}^{N}\bigg[\Delta J_i^{\top}(y)\Lambda_i\bigg(-\Delta J_i(y)+\theta_i\bigg(u_{i+1}^{N}K\Delta y+\sum_{j=i+1}^{N} u_{i+1}^{j-1}\Delta J_j(y)\bigg)\bigg)\bigg].\label{S-thorought}
 \end{align} 
 Now let us notice that for any $i\in\{0,\ldots,N\},$
 \begin{align*}
 \beta_i v_i-\phi_i(v_i)=(\beta_i-\alpha_i)v_i-(
 \phi_i(v_i)-\alpha_iv_i).
 \end{align*}
 And using \eqref{ui-thetai}, and \eqref{tphi}, it holds that
 \begin{align*}
 \beta_i v_i-\phi_i(v_i)=\theta_iv_i-\tilde{\phi}_i(v_i),
 \end{align*}
 which thanks to \eqref{Ji}, gives
 \begin{align}
 \overline{W} W_0\cdots W_{i-1}(\beta_i v_i-\phi_i(v_i))
 =\theta_i \overline{W} W_0\cdots W_{i-1}v_i-J_i(y).\label{overW-c}
 \end{align}
 Proceeding as in the proof of Claim \ref{Claim-u}, we get  by iteration that for any $i\in\{0,\ldots,N\},$
 \begin{align*}
 v_i=u_{i+1}^{N}W_{i}\cdots W_NL_Ny+\sum_{j=i+1}^{N}u_{i+1}^{j-1}W_{i}\cdots W_{j-1}\tilde{\phi}_j(v_{j}).
 \end{align*}
 Plugging this into \eqref{overW-c} and using notation \eqref{Lambdai-K-Kg} and \eqref{Ji}, give
 \begin{align*}
 \overline{W} W_0\cdots W_{i-1}(\beta_i v_i-\phi_i(v_i))= 
 -J_i(y) +\theta_i \bigg(u_{i+1}^{N}Ky+\sum_{j=i+1}^{N}u_{i+1}^{j-1}J_j(y)\bigg).
 \end{align*}
 This in particular yields,
 \begin{align*}
 \overline{W} W_0\cdots W_{i-1}(\beta_i\Delta v_i-\Delta\phi_i(v_i))
 = 
 -\Delta J_i(y) +\theta_i \bigg(u_{i+1}^{N}K\Delta y+\sum_{j=i+1}^{N}u_{i+1}^{j-1}\Delta J_j(y)\bigg).
 \end{align*}
 Thus \eqref{S-thorought} can be rewritten as 
 \begin{align*}
 \mathcal{S}(y)=2\Delta J_0^{\top}(y)\Lambda_0\overline{W}(\beta_0\Delta v_0-\Delta\phi_0(v_0))+2\sum_{i=1}^{N}\Delta J_i^{\top}(y)\Lambda_i\overline{W} W_0\cdots W_{i-1}(\beta_i\Delta v_i-\Delta\phi_i(v_i)).
 \end{align*} 
 The conclusion follows from \eqref{deltaJ}, 
%we get 
% \begin{align*}
% \mathcal{S}(y)=\sum_{i=0}^{N}\bigg(\overline{W}\circ W_0\circ\ldots\circ W_{i-1}(\Delta\phi_i(v_i)-\alpha_i\Delta v_i)\bigg)^{\top}\Lambda_i\\
% \times\bigg(\overline{W}\circ W_0\circ\ldots\circ W_{i-1}(\beta_i\Delta v_i-\Delta\phi_i(v_i))\bigg).
% \end{align*} 
 and since $\lambda_i=(\lambda_i^1,\ldots,\lambda_i^p)^{\top},$ $\overline{W}=(\overline{W}^1,\ldots,\overline{W}^p)^{\top}.$

\subsection{Proof of Theorem~\ref{Th-stab-rob}}\label{Sec-Proof-Th-stab-rob}

We consider the same Lyapunov function
$V(y):=(y-y^*)^{\top}Q(y-y^*),$ and we have by using \eqref{syst-EDO} and the fact that $(y^*,u^*, d^*)$ is an equilibrium of \eqref{syst-EDO}, that
\begin{align}
\dot{V}=\begin{bmatrix}
y-y^*\\
u-u^*\\
d-d^*
\end{bmatrix}^{\top}\begin{bmatrix}
A^{\top}Q+QA\ &\star &\star\\
B^{\top}Q\ &0 &\star\\
B_d^{\top} Q &0 &0
\end{bmatrix}\begin{bmatrix}
y-y^*\\
u-u^*\\
d-d^*
\end{bmatrix}.
\end{align}
Performing exactly the reasoning as in the proof of Theorem~\ref{Th1-DelayNN-local-ODE} stated in Section~\ref{Sec-Proof-Th1-Delay}, we get for any $y\in \mathbb{R}^n,$
\begin{align*}
\dot{V}=\begin{bmatrix}
G(y)\\ \\
\Delta d
\end{bmatrix}^{\top}&\begin{bmatrix}
(A+B\mathcal{K})^{\top}Q+Q(A+B\mathcal{K}) &\star &\star\\
M(\lambda,K,Q) &T(\lambda) &\star\\
B_d^{\top}Q &0 &0
\end{bmatrix}\begin{bmatrix}
G(y)\\ \\
\Delta d
\end{bmatrix}-\mathcal{S}(y),
\end{align*} where $G$ and $\mathcal{S}$ are respectively defined in \eqref{Yx} and \eqref{S} and $\Delta d=d-d^*.$ By adding and subtracting $\gamma\|d-d^*\|^2,$ we obtain 
\begin{align*}
\dot{V}=\begin{bmatrix}
G(y)\\ \\
\Delta d
\end{bmatrix}^{\top}\hspace{-1ex}\begin{bmatrix}
(A+B\mathcal{K})^{\top}Q+Q(A+B\mathcal{K}) &\star &\star\\
M(\lambda,K,Q) &T(\lambda) &\star\\
B_d^{\top}Q &0 &-\gamma I
\end{bmatrix}
\begin{bmatrix}
G(y)\\ \\
\Delta d
\end{bmatrix}-\mathcal{S}(y)+\gamma\|d-d^*\|^2.
\end{align*}
Thanks to the LMI \eqref{main-cond-EDO-rob} and the expression \eqref{Yx}, we get that there exists $\varepsilon>0,$ such that for any $y\in \mathbb{R}^n,$
\begin{align*}
\dot{V}(y)\leq-\varepsilon\|y-y^*\|^2-\mathcal{S}(y)+\gamma\|d-d^*\|^2.
\end{align*}
Using \eqref{assump-ode-rob} with the sector condition, and applying \cite[Lemma 1]{Hindi1998analysis} as in the proof of Theorem~\ref{Th1-DelayNN-local-ODE}, it holds that $\mathcal{S}(y)\geq 0$ for any $y\in \varPi_{r}(y^*,Q).$ This yields that,  for any $y\in \varPi_{r}(y^*,Q),$
\begin{align}
\dot{V}(y)\leq-\varepsilon\|y-y^*\|^2+\gamma\|d-d^*\|^2.\label{Vdyt}
\end{align}
In view of the expression of $V,$ this gives that for any $t\geq 0,$
\begin{align*}
\dot{V}(y(t))\leq-\frac{\varepsilon V(y(t))}{\lambda_{\max}(Q)} +\gamma\|d(t)-d^*\|^2, \quad \forall y\in \varPi_{r}(y^*,Q).
\end{align*}
Invoking the comparison Lemma, as in \cite{Khalil2002-Nonlinear}, we get for any $y\in \varPi_{r}(y^*,Q)$ and all $t\geq 0$
\begin{align}
V(y(t))\leq e^{-(\varepsilon/\lambda_{\max}(Q))t}V(y(0)) +\gamma\|d-d^*\|^2_{L^2}.\label{erf}
\end{align}
In particular, by using \eqref{d-bound}, we get for any $y\in \varPi_{r}(y^*,Q)$
\begin{align*}
V(y(t))\leq V(y(0)) +\gamma d_0, \quad \forall t\geq 0.
\end{align*} 
Thus if $y(0)\in \varPi_{r-\gamma d_0}(Q,y^*),$ i.e. if $V(y(0))\leq r-\gamma d_0$ then
\begin{align*}
V(y(t))\leq r, \quad \forall t\geq 0,
\end{align*} which means that $y(t)\in \varPi_{r}(Q,y^*).$ In other words,
\begin{align*}
y(0)\in \varPi_{r-\gamma d_0}(Q,y^*)\quad \Rightarrow\quad y(t)\in \varPi_{r}(Q,y^*).
\end{align*} 
This implies that the inequality \eqref{erf} holds true for any $y(0)\in \varPi_{r-\gamma d_0}(Q,y^*).$ Consequently, for any $y(0)\in \varPi_{r-\gamma d_0}(Q,y^*),$ 
\begin{align*}
\|y(t)-y^*\|\leq ke^{-\sigma t}\|y(0)-y^*\| +\tilde{\gamma}^{1/2}\|d-d^*\|_{L^2}.
\end{align*} where $k:=[\lambda_{\max}(Q)/\lambda_{\min}(Q)]^{1/2},$ $\sigma:=\varepsilon/(2\lambda_{\max}(Q)).$

\section{Conclusion}\label{Sec-conclu}

A novel neural-network architecture with infinitely many layers and neurons is introduced in this paper, referred to as DelayNet. We provide a rigorous mathematical analysis establishing the well-posedness of this representation and demonstrate that it generalizes standard neural-network architecture in which there is only a finite number of layers and neurons. Beyond the theoretical results, we provide a systematic construction procedure of finite depth/width NN from the DelayNet. Moreover, we address the stabilization of ordinary differential equations by designing feedback controllers based on this DelayNet. As a result, our results encompass and extend several existing NN-based stabilization frameworks, including those stated in \cite{LokoCDC2026,Yin-Arcak2021-stability}. In particular, no size restriction is required in our result.  

Future research will focus on the design of feedback controllers for more complex class of systems such as partial differential equations. Another promising direction consists in developing neural-network representations capable of processing infinite-dimensional inputs, thereby extending the scope of the proposed framework to a broader class of distributed-parameter systems with in-domain control \cite{Krstic2023machine}.

%\section*{Acknowledgment}
%
%The preferred spelling of the word ``acknowledgment'' in American English is 
%without an ``e'' after the ``g.'' Use the singular heading even if you have 
%many acknowledgments. Avoid expressions such as ``One of us (S.B.A.) would 
%like to thank $\ldots$ .'' Instead, write ``F. A. Author thanks $\ldots$ .'' In most 
%cases, sponsor and financial support acknowledgments are placed in the 
%unnumbered footnote on the first page, not here.

\section*{References}

\bibliography{ReferencesNN}

@book{Neal2012bayesian,
	title={Bayesian learning for neural networks},
	author={Neal, R. M.},
	year={1994},
	publisher={PhD thesis, Dept. of Computer Science, University of
	Toronto}
}

@article{Ch-Mircea-Bogdan,
	title={A Unified Representation of Neural Networks Architectures},
	author={Prieur, C. and Lazar, M. and Robu, B.},
	journal={Preprint arXiv:2512.17593},
	year={2025}
}

@inproceedings{LeRoux2007continuous,
	title={Continuous neural networks},
	author={Le Roux, N. and Bengio, Y.},
	booktitle={Artificial Intelligence and Statistics},
	pages={404--411},
	year={2007},
	organization={PMLR}
}

@article{Chen2018neural,
	title={Neural ordinary differential equations},
	author={Chen, R. TQ and Rubanova, Y. and Bettencourt, J. and Duvenaud, D. K},
	journal={Advances in neural information processing systems},
	volume={31},
	year={2018}
}

@article{Yin-Arcak2021-stability,
	title={Stability analysis using quadratic constraints for systems with neural network controllers},
	author={Yin, H. and Seiler, P. and Arcak, M.},
	journal={IEEE Trans.  Aut. Cont.},
	pages={1980--1987},
	year={2021},
	publisher={IEEE}
}

@book{Khalil2002-Nonlinear,
	title={Nonlinear Systems},
	author={Khalil, H. K.},
	year={2002},
	publisher={Prentice Hall}
}

@inproceedings{Hindi1998analysis,
	title={Analysis of linear systems with saturation using convex optimization},
	author={Hindi, H. and Boyd, S.},
	booktitle={Proceedings of the 37th IEEE CDC},
	pages={903--908},
	year={1998},
	organization={IEEE}
}

@book{Kapila2002actuator,
	title={Actuator saturation control},
	author={Kapila, V. and Grigoriadis, K.},
	year={2002},
	publisher={CRC Press}
}

@article{da2003local,
	title={Local stabilization of linear systems under amplitude and rate saturating actuators},
	author={{Gomes da Silva Jr}, J.M. and Tarbouriech, S. and Garcia, G.},
	journal={IEEE Trans.  Aut. Cont.},
	pages={842--847},
	year={2003},
	publisher={IEEE}
}

@article{bateman2003analysis,
	title={An analysis and design method for linear systems under nested saturation},
	author={Bateman, A. and Lin, Z.},
	journal={Syst. \& Cont. Lett.},
	pages={41--52},
	year={2003},
	publisher={Elsevier}
}

@article{campo1990robust,
	title={Robust control of processes subject to saturation nonlinearities},
	author={Campo, PJ. and Morari, M.},
	journal={Computers \& Chemical Engineering},
	pages={343--358},
	year={1990},
	publisher={Elsevier}
}

@article{fazlyab2020safety,
	title={Safety verification and robustness analysis of neural networks via quadratic constraints and semidefinite programming},
	author={Fazlyab, M. and Morari, M. and Pappas, G. J.},
	journal={IEEE Trans. Aut. Cont.},
	pages={1--15},
	year={2020},
	publisher={IEEE}
}

@article{fazlyab2019efficient,
	title={Efficient and accurate estimation of lipschitz constants for deep neural networks},
	author={Fazlyab, M. and Robey, A. and Hassani, H. and Morari, M. and Pappas, G.},
	journal={Advances in neural information processing systems},
	volume={32},
	year={2019}
}

@article{pauli2021training,
	title={Training robust neural networks using Lipschitz bounds},
	author={Pauli, P. and Koch, A. and Berberich, J. and Kohler, P. and Allg{\"o}wer, F.},
	journal={IEEE Cont. Syst. Lett.},
	pages={121--126},
	year={2021},
	publisher={IEEE}
}

@article{jin2020stability,
	title={Stability-certified reinforcement learning: A control-theoretic perspective},
	author={Jin, M. and Lavaei, J.},
	journal={IEEE Access},
	pages={229086--229100},
	year={2020},
	publisher={IEEE}
}

@article{kim2018standard,
	title={Standard representation and unified stability analysis for dynamic artificial neural network models},
	author={Kim, K.-Ki K. and Patr{\'o}n, E. R. and Braatz, R. D.},
	journal={Neural Networks},
	pages={251--262},
	year={2018},
	publisher={Elsevier}
}

@article{tarbouriech2006stability,
	title={Stability analysis and stabilization of systems presenting nested saturations},
	author={Tarbouriech, S. and Prieur, C. and {Gomes da Silva Jr}, J.M.},
	journal={IEEE Trans. Aut. Cont.},
	pages={1364--1371},
	year={2006},
	publisher={IEEE}
}

@article{Hedesh2024ensuring,
	title={Ensuring both positivity and stability using sector-bounded nonlinearity for systems with neural network controllers},
	author={Hedesh, H. M. and Siami, M.},
	journal={IEEE Cont. Syst. Lett.},
	pages={1685--1690},
	year={2024},
	publisher={IEEE}
}

@inproceedings{Newton2022stability,
	title={Stability of non-linear neural feedback loops using sum of squares},
	author={Newton, M. and Papachristodoulou, A.},
	booktitle={Proceedings of the 61st IEEE CDC},
	pages={6000--6005},
	year={2022},
	organization={IEEE}
}

@article{Bishop1994,
	author = {Bishop, C. M.},
	title = {Neural networks and their applications},
	journal = {Review of Scientific Instruments},
	pages = {1803-1832},
	year = {1994},

}

@article{LokoCDC2026,
	title={Stabilization of linear finite-dimensional systems using continuous neural networks},
	author={Loko, E. and Meurer, T. and Prieur, C.},
	journal={to appear in Proceedings of the 65th IEEE Conference on Decision and Control, Honolulu Hawaii USA},
	year={2026}
}

@book{Hale2013-introduction,
	title={Introduction to functional differential equations},
	author={Hale, J. K. and Lunel, S. M. V.},
	year={2013},
	publisher={Springer Science \& Business Media}
}

@inproceedings{tarbouriech20052,
	title={${L}^2$ performance design problem for systems presenting nested saturations},
	author={Tarbouriech, S. and Prieur, C. and da Silva Jr, JM. G.},
	booktitle={Proceedings of the 44th IEEE Conference on Decision and Control},
	pages={5000--5005},
	year={2005},
	organization={IEEE}
}

@article{Wang2017neural,
	title={Neural network learning and robust stabilization of nonlinear systems with dynamic uncertainties},
	author={Wang, D. and Liu, D. and Mu, C. and Zhang, Y.},
	journal={IEEE transactions on neural networks and learning systems},
	volume={29},
	pages={1342--1351},
	year={2017},
	publisher={IEEE}
}

@article{Levin1993control,
	title={Control of nonlinear dynamical systems using neural networks: Controllability and stabilization},
	author={Levin, A. U. and Narendra, K. S.},
	journal={IEEE Transactions on neural networks},
	volume={4},
	pages={192--206},
	year={1993},
	publisher={IEEE}
}

@inproceedings{Aydinoglu2021stability,
	title={Stability analysis of complementarity systems with neural network controllers},
	author={Aydinoglu, A. and Fazlyab, M. and Morari, M. and Posa, M.},
	booktitle={Proceedings of the 24th International Conference on Hybrid Systems: Computation and Control},
	pages={1-10},
	year={2021}
}

@article{Alleyne1997comparison,
	title={A comparison of alternative intervention strategies for unintended roadway departure {(URD)} control},
	author={Alleyne, A.},
	journal={Vehicle System Dynamics},
	volume={27},
	pages={157--186},
	year={1997},
	publisher={Taylor \& Francis}
}

@article{Lessard2016analysis,
	title={Analysis and design of optimization algorithms via integral quadratic constraints},
	author={Lessard, L. and Recht, B. and Packard, A.},
	journal={SIAM Journal on Optimization},
	volume={26},
	pages={57--95},
	year={2016},
	publisher={SIAM}
}

@article{VEENMAN20161,
	title = {Robust stability and performance analysis based on integral quadratic constraints},
	journal = {European Journal of Control},
	volume = {31},
	pages = {1-32},
	year = {2016},
	issn = {0947-3580},
	doi = {https://doi.org/10.1016/j.ejcon.2016.04.004},
	url = {https://www.sciencedirect.com/science/article/pii/S0947358016300097},
	author = {Joost V. and Carsten W. S. and Hakan K.}
}

@article{Megretski1997system,
	title={System analysis via integral quadratic constraints},
	author={Megretski, A. and Rantzer, A.},
	journal={IEEE Transactions on automatic control},
	volume={42},
	pages={819--830},
	year={1997},
	publisher={IEEE}
}

@inproceedings{Xu2021multi,
	title={Multi-scale neural odes for 3{D} medical image registration},
	author={Xu, J. and Chen, E. Z and Chen, X. and Chen, T. and Sun, S.},
	booktitle={International Conference on Medical Image Computing and Computer-Assisted Intervention},
	pages={213--223},
	year={2021},
	organization={Springer}
}

@inproceedings{Wu2022nodeo,
	title={Nodeo: A neural ordinary differential equation based optimization framework for deformable image registration},
	author={Wu, Y. and Jiahao, T. Z and Wang, J. and Yushkevich, P. A and Hsieh, M A. and Gee, J. C},
	booktitle={Proceedings of the IEEE/CVF conference on computer vision and pattern recognition},
	pages={20804--20813},
	year={2022}
}

@article{Chen2025survey,
	title={A survey on deep learning in medical image registration: New technologies, uncertainty, evaluation metrics, and beyond},
	author={Chen, J. and Liu, Y. and Wei, S. and Bian, Z. and Subramanian, S. and Carass, A. and Prince, J. L and Du, Y.},
	journal={Medical Image Analysis},
	volume={100},
	pages={103385},
	year={2025},
	publisher={Elsevier}
}

@InProceedings{Solodskikh_2023_CVPR, 
	author = {Solodskikh, K. and Kurbanov, A. and Aydarkhanov, R. and Zhelavskaya, I. and Parfenov, Y. and Song, D. and Lefkimmiatis, S.}, 
	title = {Integral Neural Networks}, 
	booktitle = {Proceedings of the IEEE/CVF Conference on Computer Vision and Pattern Recognition (CVPR)}, 
	month = {June}, 
	year = {2023}, 
	pages = {16113-16122} 
}

@article{Cybenko1989approximation,
	title={Approximation by superpositions of a sigmoidal function},
	author={Cybenko, G.},
	journal={Mathematics of control, signals and systems},
	volume={2},
	number={4},
	pages={303--314},
	year={1989},
	publisher={Springer}
}

@inproceedings{Sontag1990nonlinear,
	title={Nonlinear output feedback design for linear systems with saturating controls},
	author={Sontag, E. D and Sussmann, H. J},
	booktitle={29th IEEE Conference on Decision and Control},
	pages={3414--3416},
	year={1990},
	organization={IEEE}
}

@article{Teel1992global,
	title={Global stabilization and restricted tracking for multiple integrators with bounded controls},
	author={Teel, A. R},
	journal={Systems \& control letters},
	volume={18},
	number={3},
	pages={165--171},
	year={1992},
	publisher={Elsevier}
}

@inproceedings{Sussmann1991stabilizability,
	title={On the stabilizability of multiple integrators by means of bounded feedback controls},
	author={Sussmann, H. J and Yang, Y.},
	booktitle={[1991] Proceedings of the 30th IEEE Conference on Decision and Control},
	pages={70--72},
	year={1991},
	organization={IEEE}
}

@inproceedings{Krstic2023machine,
	title={Machine learning: Bane or boon for control?},
	author={Krstic, M.},
	booktitle={2023 62nd IEEE Conference on Decision and Control (CDC)},
	pages={5987--5987},
	year={2023},
	organization={IEEE}
}
\bibliographystyle{plain}

\section{Appendix}\label{Append}
\subsection{Intermediate results for the proofs of Theorem~\ref{Cor-nlf} and \ref{Cor-homo}}\label{Sec-Steps}
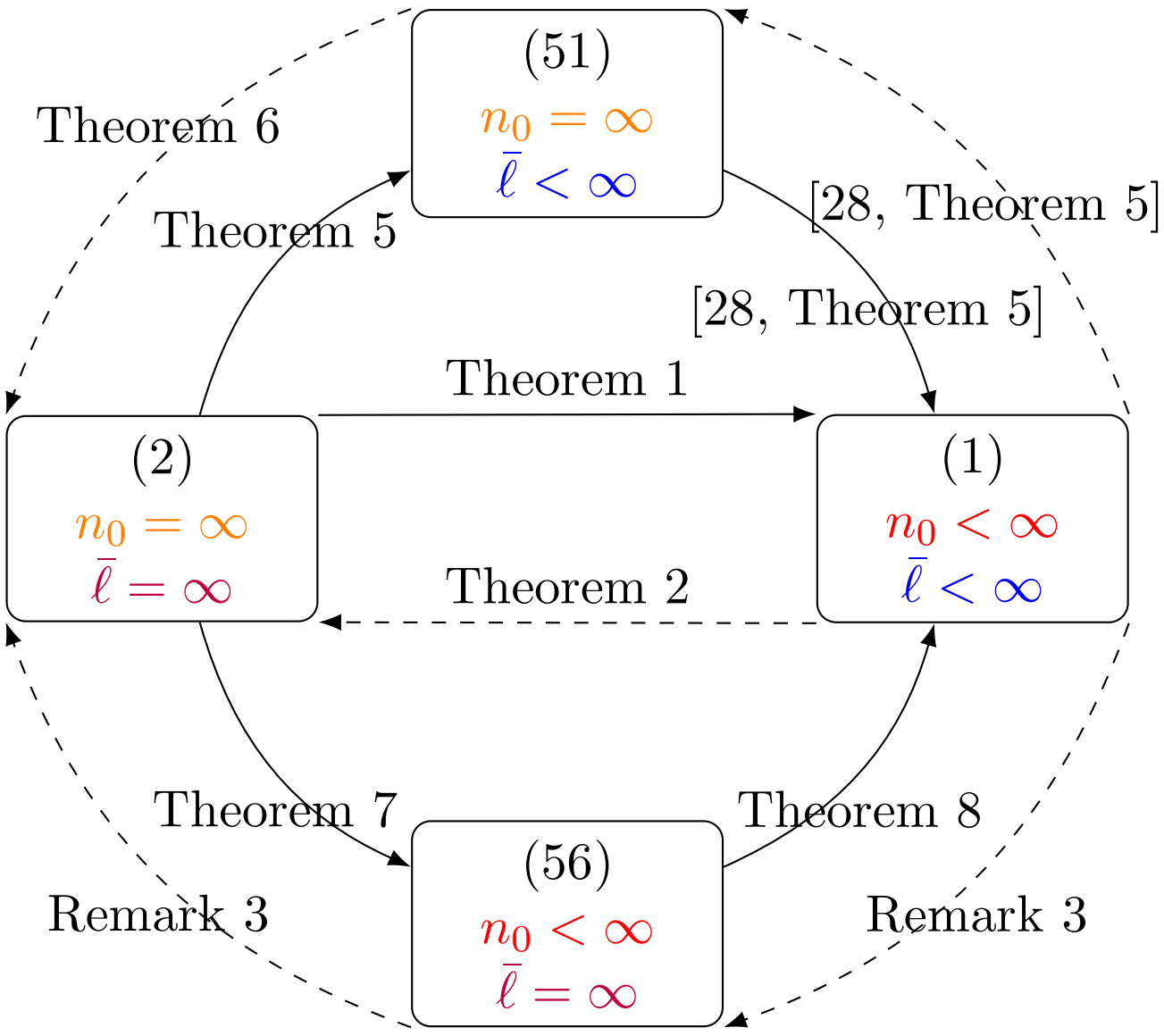
\begin{figure}[ht]
	\centering
	\begin{tikzpicture}[
	>=Latex,
	node distance=1cm,
	every node/.style={font=\small},
	box/.style={
		draw,
		rectangle,
		rounded corners=4pt,
		minimum width=2.3cm,
		minimum height=1.2cm,
		align=center
	}]
	
	% Nodes
	\node[box] (A) at (0,0) {
		\eqref{Neutral-NN}\\
		\textcolor{orange}{$n_0=\infty$}\\
		\textcolor{purple}{$\bar{\ell}=\infty$}
	};
	
	\node[box] (B) at (3,3) {
		\eqref{syst-CNN}\\
		\textcolor{orange}{$n_0=\infty$}\\
		\textcolor{blue}{$\bar{\ell}<\infty$}
	};
	
	\node[box] (C) at (3,-3) {
		\eqref{syst-NN-linf}\\
		\textcolor{red}{$n_0<\infty$}\\
		\textcolor{purple}{$\bar{\ell}=\infty$}
	};
	
	\node[box] (D) at (6,0) {
		\eqref{syst-NN-nlf}\\
		\textcolor{red}{$n_0<\infty$}\\
		\textcolor{blue}{$\bar{\ell}<\infty$}
	};
	
	\draw[->] (A) to[bend left=25]
	node[midway, above] {Theorem~\ref{Theo-approxim}} (B);
	
	\draw[->, dashed] (B.north west) to[bend right=25] 
	node[midway, above] {Theorem~\ref{Theo-homogene}}(A.north west);
	
	\draw[->] (A) to[bend right=25]
	node[midway, below] {Theorem~\ref{Theo-approxim-nf}} (C);
	
	\draw[->, dashed] (C.south west) to[bend left=25]
	node[midway, below] {Remark~\ref{Remark-homo}} (A.south west);
	
	\draw[->] (A.north east) to [right=25]
	node[midway, above] {Theorem~\ref{Cor-nlf}} (D.north west);
	
	\draw[->, dashed] (D.south west) to [right=25]
	node[midway, above] {Theorem~\ref{Cor-homo}} (A.south east);
	
	\draw[->] (B) to[bend left=25]
	node[midway, below] {\cite[Theorem~5]{Ch-Mircea-Bogdan}} (D);
	
	\draw[->, dashed] (D.north east) to[bend right=25]
	node[midway, below] {\cite[Theorem~5]{Ch-Mircea-Bogdan}} (B.north east);
	
	\draw[->] (C) to[bend right=25]
	node[midway, below] {Theorem~\ref{Theo-approxim-nlf}} (D);
	
	\draw[->, dashed] (D.south east) to[bend left=25]
	node[midway, below] {Remark~\ref{Remark-homo}} (C.south east);
	
	\end{tikzpicture}
	\caption{Relations between NNs, $n_0=\text{width},$ $\bar{\ell}=\text{depth},$ $``\rightarrow"=\text{approximation},$ $``\dashleftarrow"=\text{homegenization}.$ }
	\label{Figure-relationsNN}
\end{figure}

This section is devoted to establish several intermediate results that constitute steps in the proofs of Theorems~\ref{Cor-nlf} and \ref{Cor-homo}. The whole section is summarized in Figure~\ref{Figure-relationsNN}. We first recall the following NN architecture: for any $y\in\mathbb{R}^n$ and $\tau\in[0,1]$,
\begin{subequations}
	\begin{align}
	z_0(\tau)&=L_0(\tau)y\label{zok}\\
	z_i(\tau)&=\Phi_i\left(\int_{0}^{1}w_i(\tau,\nu)z_{i-1}(\nu)d\nu\right),   i\in \left\{1,\ldots,\bar{\ell}\right\} \label{zik}\\
	\bar{u}&=\int_0^1 w_{\bar{\ell}+1}(\tau)z_{\bar{\ell}}(\tau)d\tau.\label{uk}
	\end{align}\label{syst-CNN}
\end{subequations}

Originally introduced in \cite{LeRoux2007continuous} for $\bar{\ell}=1$ under the name of continuous NN, the architecture \eqref{syst-CNN} consists of $\bar{\ell}$ layers, each containing infinitely many neurons continuously distributed over $[0,1]$. In \cite{Ch-Mircea-Bogdan}, it was rigorously established that \eqref{syst-CNN} provides a mathematical extension of the standard NN \eqref{syst-NN-nlf} to the case of infinite neurons.

Therefore, to establish that the DelayNet \eqref{Neutral-NN} constitutes a general extension of the standard NN \eqref{syst-NN-nlf}, as stated in Theorems~\ref{Cor-nlf} and \ref{Cor-homo}, it suffices to show that the DelayNet \eqref{Neutral-NN} extends the continuous NN \eqref{syst-CNN}. To this end, we establish the following results.
\begin{theorem}[From infinite to finite layers]\label{Theo-approxim}
	Let $\ell, \varepsilon, R$ be some positive constants. Consider
	$L, w, \overline{w}, \phi$ satisfying Assumption~\ref{Assump-continuity} and condition \eqref{ini-L0}. Then, there exists $\delta \in (0,\ell)$ such that the system \eqref{Neutral-NN} is well-posed. Moreover, there exist an integer $\bar{\ell}\in\mathbb{N}^*$, functions $L_0, w_{\bar{\ell}+1}, w_i $, and $\Phi_i$ for $i\in\{1,\dots,\bar{\ell}\}$, such that the continuous NN \eqref{syst-CNN}  is well-posed. Furthermore, for every $y \in B(0,R)$,
	\begin{align}
	\|u-\bar{u}\|\leq \varepsilon.\label{u-ub}
	\end{align} 
\end{theorem}

\begin{theorem}[From finite to infinite layers]\label{Theo-homogene}
		 Let $L_0\in C([0,1],\mathbb{R}^{1\times n}),$ $\overline{w}\in C([0,1], \mathbb{R}^{p})$ and  $(w_{1},\ldots,w_{\ell_N})_{N\in \mathbb{N}^*},$ $(\Phi_{1},\ldots,\Phi_{\ell_N})_{N\in \mathbb{N}^*},$ be uniformly bounded, equicontinuous and of bounded variation sequences such  that for any $N\in \mathbb{N}^*,$ and any $i_N\in \{1,\ldots,\ell_N\},$
		\begin{align}
		\|w_{i_N}-w_{i_N-1}\|_{\infty}\leq \frac{1}{\ell_N},\
		\|\Phi_{i_N}-\Phi_{i_N-1}\|_{\infty}\leq \frac{1}{\ell_N},\label{hypo-wi}
		\end{align} 
		where $w_0=w_1$ and $\Phi_0$ satisfies for any $y\in \mathbb{R}^n$
		\begin{align}
		L_0(\tau)y=\Phi_0\left(\int_0^1 w_0(\tau,\nu)L_0(\nu)yd\nu\right), \ \forall \tau\in [0,1].\label{cond-homo-th6}
		\end{align} We also assume that the sequence of NN defined as: for all $y\in \mathbb{R}^n,$ $\tau\in [0,1],$ $i_N\in \left\{1,\ldots,\ell_N\right\}$
		\begin{subequations}\label{syst-CNN-app}
			\begin{align}
			z_{0}(\tau)&=L_0(\tau)y\label{zok-app}\\
			z_{i_N}(\tau)&=\Phi_{i_N}\left(\int_{0}^{1}w_{i_N}(\tau,\nu)z_{i_N-1}(\nu)d\nu\right), \label{zik-app}\\
			\bar{u}_N&=\int_0^1 \overline{w}(\tau)z_{\ell_N}(\tau)d\tau,\label{uk-app}
			\end{align}
		\end{subequations}  is well-defined. Then, there exist $\ell>0,$ functions $L,$ $\Phi,$ $w,$ $z$ and vector $u$ such that the model \eqref{Neutral-NN} is well-posed. Moreover, there exists a converging subsequence $(\tilde{u}_N)_N$ of $(\bar{u}_N)_N$ such that for any $R>0$ and any $y\in B(0,R),$  
		\begin{align*}
		\lim_{N\to+\infty}\|u-\tilde{u}_N\|=0.
		\end{align*} 
\end{theorem}

Theorems~\ref{Theo-approxim} and \ref{Theo-homogene} establish that, for any radius $R>0$, the output generated by a given DelayNet \eqref{Neutral-NN} can be made arbitrarily close to that generated by a continuous NN \eqref{syst-CNN}, for all inputs belonging to the ball $B(0,R)$. In particular, these results show that \eqref{Neutral-NN} can be interpreted as the infinite-depth limit of a sequence of continuous NN \eqref{syst-CNN}. Since the same result was already known from \cite[Theorem 5]{Ch-Mircea-Bogdan} between NN \eqref{syst-NN-nlf} and \eqref{syst-CNN}, i.e. it is yet established that the continuous NN \eqref{syst-CNN} constitutes an extension of the standard NN \eqref{syst-NN-nlf}, we consequently deduce that the DelayNet \eqref{Neutral-NN} provides a mathematical extension of the standard NN \eqref{syst-NN-nlf}. In other words, as illustrated in Figure~\ref{Figure-relationsNN}, the main results can be summarized as follows:
\begin{center}
Theorem~\ref{Cor-nlf} = Theorem~\ref{Theo-approxim}+\cite[Theorem 5]{Ch-Mircea-Bogdan}\\
Theorem~\ref{Cor-homo} = Theorem~\ref{Theo-homogene}+\cite[Theorem 5]{Ch-Mircea-Bogdan}.
\end{center}  
Due to this, we only provide the proofs of Theorem~\ref{Theo-approxim} and \ref{Theo-homogene} respectively in Section~\ref{Sec-Proof-Theo-approxim} and \ref{Sec-Proof-homo}.

%\textcolor{blue}{In the light of the above reasoning, a straightforward question is whether a mathematical representation of NN in which there is an infinite number of layer exits. This question was first addressed in \cite{Chen2018neural}, where the authors introduce }
%It is worth emphasizing that NNs endowed with a continuum structure naturally connect with dynamical systems theory. This connection allows one to exploit concepts such as stability, and regularity, which can yield improved performance and more efficient training procedures compared to their discrete counterparts. Applications of these ideas have been particularly successful in medical image analysis; see for example \cite{Chen2025survey,Solodskikh_2023_CVPR,Wu2022nodeo,Xu2021multi}.

%\textcolor{blue}{}

%\subsection{Difference-delay neural network (DelayNet)}

Another neural network architecture that deserves consideration is the following. For any $y\in\mathbb{R}^n,$
	\begin{subequations}\label{syst-NN-linf}
		\begin{align}
		Z(s)&=\mathcal{L}(s)y, \quad \forall s\in [-\delta,0]\label{Zok}\\
		Z(s)&=\psi\left(s,\mathcal{W}(s)Z(s-\delta)\right), \ \quad \forall s\in [0,\ell] \label{Zik}\\
		U&= \mathcal{W}_{\ell+1}Z(\ell),\label{Uk}
		\end{align}
	\end{subequations}
	The architecture \eqref{syst-NN-linf} is characterized by an infinite number of layers, with each layer containing a finite number of neurons. In other words, this model allows only the depth to be infinite while the width is finite. In \eqref{syst-NN-linf}, $\mathcal{L}\in C([-\delta,0],\mathbb{R}^{n_0\times n}),$ $\mathcal{W}_{\ell+1}\in \mathbb{R}^{p\times n_0},$ $\mathcal{W}\in C([0,\ell],\mathbb{R}^{n_0\times n_0})$ and $\psi\in C([0,\ell]\times \mathbb{R}^{n_0}, \mathbb{R}^{n_0}).$ $Z(s)\in \mathbb{R}^{n_0}$ is the state of the NN at layer $s$ and $n_0$ is the number of neurons inside each layer. It is simple to see that the ODEnet is a particular case of \eqref{syst-NN-linf}. Indeed, if for instance
	\begin{align*}
	\mathcal{W}(s)\equiv 1, \quad \psi(s,Z(s-\delta))=Z(0)+\int_0^sf(t,Z(t))dt
	\end{align*} where $f$ is a given Lipschitz function, then
	\begin{align*}
	Z(s)=Z(0)+\int_0^sf(t,Z(t))dt,
	\end{align*} which by derivation yields the ODEnet (see \cite{Chen2018neural,Ch-Mircea-Bogdan}).

An alternative proof of Theorem~\ref{Cor-nlf} can be obtained by combining the following results (as illustrated in Figure~\ref{Figure-relationsNN}).
% In the light of Theorem~\ref{Theo-approxim}, it is natural to investigate whether the model \eqref{Neutral-NN} can also be approximated by the NN \eqref{syst-NN-linf} consisting in infinitely many layers, each containing only finitely many neurons. The following theorem (stated in Section~\ref{Sec-Proof-Theo-approxim-nf}), provides such a result.
\begin{theorem}[From infinite to finite neurons]\label{Theo-approxim-nf}
	Let $\ell,\delta, R$ be some positive constants. Consider the model \eqref{Neutral-NN} with continuous parameter functions $L, w, \overline{w}$ and globally Lipschitz activation function  $\phi$ satisfying $\phi(\cdot,0)=0$ and Assumption~\ref{L0ini}. Then, there exist $\varepsilon>0,$ $n_0\in \mathbb{N}^*,$ matrices $\mathcal{L},$ $\mathcal{W}_{\ell+1},$ $\mathcal{W}$ and $\psi$ such that for any $y\in \mathbb{R}^n,$ the system \eqref{syst-NN-linf} is well-posed and for any $y\in B(0,R),$ $\|u-U\|\leq \varepsilon.$
%	\begin{align}
%	\|u-U\|\leq \varepsilon.\label{u-U}
%	\end{align}
\end{theorem} 
\begin{theorem}[From NN \eqref{syst-NN-linf} to NN \eqref{syst-NN-nlf}]\label{Theo-approxim-nlf}
	Let $\ell, \delta, R$ be some positive constants and let $n_0\in\mathbb{N}^*.$ Consider the model \eqref{syst-NN-linf} with continuous parameters $\mathcal{L},$ $\mathcal{W},$ $\mathcal{W}_{\ell+1}$ and globally Lipschitz activation function $\psi$ satisfying $\psi(\cdot,0)=0$ with for any $y\in \mathbb{R}^n,$ $\mathcal{L}(0)y=\psi(0,\mathcal{W}(0)\mathcal{L}(-\delta)y).$
%	\begin{align}
%	\mathcal{L}(0)y=\psi(0,\mathcal{W}(0)\mathcal{L}(-\delta)y).\label{iniMatL}
%	\end{align}  
	Then, there exist $\bar{\ell}>0$  and $\mathcal{L}_0,$ $\mathcal{W}_{\bar{\ell}+1},$ $\mathcal{W}_i,$ $\Psi_i$ for $i\in\{1,\ldots,\bar{\ell}\}$ such that for any $y\in \mathbb{R}^n,$ the NN \eqref{syst-NN-nlf}, is well-posed. Furthermore there exists $\varepsilon>0$ such that for any $y\in B(0,R),$ $\|U-\mathcal{U}\|\leq \varepsilon.$
%	\begin{align}
%	\|U-\mathcal{U}\|\leq \varepsilon.\label{U-Uf}
%	\end{align}
\end{theorem}

We omit the proofs of Theorem~\ref{Theo-approxim-nf} and \ref{Theo-approxim-nlf} to facilitate readability and for the place issue.  
\begin{remark}[From \eqref{syst-NN-nlf} to \eqref{syst-NN-linf} and to \eqref{Neutral-NN}]\label{Remark-homo}
	Similarly to Theorem~\ref{Theo-homogene} and \cite[Theorem~5]{Ch-Mircea-Bogdan}, one can establish homogenization relations between the NN architectures \eqref{syst-NN-nlf}, \eqref{Neutral-NN} and \eqref{syst-NN-linf}. More precisely, the DelayNet \eqref{Neutral-NN} can be interpreted as the limit of a sequence of NNs \eqref{syst-NN-linf}, which, in turn, can be regarded as the limit of a sequence of discrete NNs \eqref{syst-NN-nlf}. Consequently, Theorem~\ref{Cor-homo} could alternatively be established by combining these homogenization results. We omit the details and the presentation of these results for the sake of readability and to avoid redundancy.
\end{remark}

%The functions $\psi, \Psi_i$ in Theorem~\ref{Theo-approxim-nf}, \ref{Theo-approxim-nlf} and Corollary~\ref{Cor-nlf} should be understood component-wisely  as for any $Z=(Z^1, \ldots,Z^{n_0})\in \mathbb{R}^{n_0},$
%	\begin{align*}
%	\psi(\cdot,Z)&=(\psi(\cdot,Z^1),\ldots,\psi(\cdot,Z^{n_0})), \\ \Psi_i(Z)&=(\Psi_i(Z^1), \ldots,\Psi_i(Z^{n_0})).
%	\end{align*}

% \textcolor{blue}{To briefly summarize this section, we conclude that in a given compact set of the input, any  NN representation $\pi$ introduced above are equivalent to the standard discrete model \eqref{syst-NN-nlf} subject to an approximation error, which is potentially non-vanishing. This error strongly depends on whether $\pi$ include infinite depth, infinite width or both.}   
% 

%The proof of each result is divided in subsections in order to facilitate the readability.
\subsection{Proof of Theorem~\ref{Theo-approxim}}\label{Sec-Proof-Theo-approxim}
\subsubsection{Well-posedness of \eqref{Neutral-NN} }\label{Sec-M1}	
Let $\varepsilon>0.$ Since the function $L(\tau,\cdot)$ is continuous on the compact set $[-\ell,0],$ and thus uniformly continuous, there exists  $\delta\in(0,\ell]$ such that for any $s,s' \in [-\ell,0]$
\begin{align}
|s-s'|\leq \delta\ \Rightarrow\ \|L(\tau,s)-L(\tau,s')\|\leq \varepsilon,\ \forall \tau\in[0,1].\label{L-exp*}
\end{align}
We consider such a $\delta$ and we define the function $z\in C([0,1]\times [-\delta,0], \mathbb{R})$ as for any $y\in \mathbb{R}^n,$ any $\tau\in [0,1] ,$
\begin{align}
z(\tau,r):=L(\tau,r)y, \quad \forall r\in [-\delta,0].\label{Neutral-NN-zt-s-p}
\end{align} 
We extend now this function $z(\tau,\cdot)$ to $(0,\delta]$ as follows: for any $s\in (0,\delta],$
\begin{align}
z(\tau,s):= \phi\left(s, \int_0^1 w(\tau,\nu,s)z(\nu,s-\delta)d\nu\right).\label{z-t-s0d}
\end{align}
This extension is well-posed because for any $s\in (0,\delta],$ $s-\delta\in (-\delta,0]$ and $z$ is well defined on $[-\delta,0]$ from \eqref{Neutral-NN-zt-s-p}. Moreover, this function $z$ is continuous on $[0,1]\times (0,\delta].$ Thus, combining with \eqref{Neutral-NN-zt-s-p}, it suffices to show that for any $\tau\in [0,1],$ $z(\tau,\cdot)$ is continuous at $0$ to conclude that $z\in C([0,1]\times [-\delta,\delta], \mathbb{R}).$ To that aim, we use \eqref{L-exp*} and \eqref{Neutral-NN-zt-s-p}, and we get for any $s\in [-\delta,0]$
\begin{align*}
\|L(\tau,s)-L(\tau,0)\|\leq \varepsilon , \quad \forall \tau\in [0,1].
\end{align*}
In other words, $\delta$ is sufficiently small as 
\begin{align*}
\lim_{s\to-\delta^+} L(\tau,s)=L(\tau,0), \quad \forall \tau\in [0,1].
\end{align*}
Thus for any $y\in \mathbb{R}^n,$ using the continuity of $\phi,$ and from \eqref{Neutral-NN-zt-s-p}-\eqref{z-t-s0d}, we get that for all $\tau\in [0,1]$ 
\begin{align*}
\lim_{s\to 0^+} z(\tau,s)
&=\phi\left(0, \int_0^1 w(\tau,\nu,0)z(\nu,-\delta)d\nu\right)\\
&=\phi\left(0, \int_0^1 w(\tau,\nu,0)L(\nu,-\delta)yd\nu\right)\\
&=\phi\left(0, \int_0^1 w(\tau,\nu,0)\lim_{s\to -\delta^+}L(\nu,s)yd\nu\right)\\
&=\phi\left(0, \int_0^1 w(\tau,\nu,0)L(\nu,0)yd\nu\right).
\end{align*} 
This with \eqref{ini-L0}, yields, for all $\tau\in [0,1]$ 
\begin{align*}
\lim_{s\to 0^+} z(\tau,s)=L(\tau,0)y. 
\end{align*} Since \eqref{Neutral-NN-zt-s-p} ensures for all $\tau\in[0,1],$
\begin{align*}
z(\tau,0)=\lim_{s\to 0^-} z(\tau,s)=L(\tau,0)y,
\end{align*} it follows that $z(\tau,\cdot)$ is continuous at $0$ and thus on $[-\delta,\delta].$

Thus, we may extend continuously $z(\tau, \cdot)$ on $[-\delta,\ell],$  as for all $\tau\in [0,1],$
\begin{align}
z(\tau,r)&=L(\tau,r)y, \ r\in [-\delta,0],\nonumber\\
z(\tau,s)&= \phi\left(s, \int_0^1 w(\tau,\nu,s)z(\nu,s-\delta)\right), \ s\in [0,\ell].\label{Neutral-NN-zt-s*}
\end{align}
By construction, $z$ is continuous. In particular, in view of the global Lipschitzness of $\phi$ with the continuity of $w$ and $L,$ there exists $c\geq 0$ such that for any $y\in \mathbb{R}^n,$ 
\begin{align}
\|z\|_{\infty}\leq c\|y\|,\label{z-Hadamard-est}
\end{align} where $c$ depends on $C_{\phi}, \|L\|_{\infty}, \|w\|_{L^1},$ $\|w(\cdot,\nu,\cdot)\|_{\infty},$ $\ell,$ and $\delta.$   Additionally, the vector $u$ given by
\begin{align}
u=\int_0^1 \overline{w}(\tau)z(\tau, \ell)d\tau,\label{Neutral-NN-u*}
\end{align} is well posed. This concludes that there exists effectively $\delta>0$ corresponding to a well-posed system \eqref{Neutral-NN}.

\subsubsection{Existence of $L_0,$ $z_i$ and approximations inequalities}
Let $\bar{\ell}:=\lfloor\frac{\ell}{\delta}\rfloor+1.$ We set for any $\tau\in [0,1],$
\begin{align}\label{L0-z0}
L_0(\tau):=L(\tau,\ell-\bar{\ell}\delta), \quad z_0(\tau):=z(\tau,\ell-\bar{\ell}\delta).
\end{align} 
%		  $,$ we get that for all $s\in[-\delta,0],$
%		  \begin{align}
%		  \|L(\tau,s)-L_0(\tau)\|\leq \varepsilon, \quad \forall \tau\in[0,1].\label{L-exp}
%		  \end{align} 
These notations combining with the equation \eqref{Neutral-NN-zt-s-p} gives
\begin{align}
z_0(\tau)=L_0(\tau)y,\quad \forall \tau\in [0,1].\label{z0-get}
\end{align}

As done for the function $L$ in \eqref{L-exp*}, we do the same for $w(\tau, \nu,\cdot)$ (since it is uniformly continuous on $[0,\ell]$) and it holds that for any $s\in [0,\ell],$ and $\tau,\nu\in [0,1],$
\begin{align*}
|s-s'|\leq \delta \quad \Rightarrow\quad \|w(\tau,\nu,s)-w(\tau,\nu,s')\|\leq \varepsilon.
\end{align*} 
It follows that for any $i\in \{1,\ldots,\bar{\ell}\}$ and any $s\in [(i-1)\delta,i\delta],$
\begin{align}
\|w(\tau,\nu,s)-w(\tau,\nu,(i-1)\delta)\|\leq \varepsilon, \quad \forall \tau, \nu\in [0,1].\label{w-exp}
\end{align}
Then, we define for all $i\in \{1,\ldots,\bar{\ell}\},$  all $\tau,\nu\in [0,1],$
\begin{subequations}\label{wi-zi}
	\begin{align}
	w_i(\tau, \nu)&:=w(\tau,\nu,(i-1)\delta), \\ z_i(\tau)&:=z(\tau,(i-1)\delta), \\ \Phi_i(\cdot)&:=\phi((i-1)\delta,\cdot).
	\end{align}
\end{subequations}

Using this notation and replacing $s$ by $(i-1)\delta,$ in \eqref{Neutral-NN-zt-s*}  we get for all $i\in \{1,\ldots,\bar{\ell}\},$
\begin{align}
z_i(\tau)=\Phi_i\left(\int_0^1 w_i(\tau,\nu)z_{i-1}(\nu)d\nu\right), \quad \forall \tau\in [0,1].\label{zi-get}
\end{align}
We finally set $w_{\bar{\ell}+1}:=\overline{w}$ and we denote by $\bar{u}$ 
\begin{align}
\bar{u}:=\int_0^1 w_{\bar{\ell}+1}(\tau)z_{\bar{\ell}+1}(\tau). \label{u-get}
\end{align}
Therefore, equations \eqref{z0-get}, \eqref{zi-get} and \eqref{u-get} shows that there exist $L_0,$ $w_i$ and $w_{\bar{\ell}+1}$ corresponding to a well-posed system \eqref{syst-CNN}.

In order to prove the estimate \eqref{u-ub}, we show this claim.
\begin{claim}\label{Claim-zi}
	Let $\varepsilon>0.$ There exist $\delta>0$, $\bar{\ell}\in \mathbb{N}^*$ and constants $C,\eta>0$ such that for any $i\in\{0,\ldots,\bar{\ell}\},$ and any $s\in [(i-1)\delta, i\delta],$
	\begin{align}
	\|z(\tau,s)-z_i(\tau)\|\leq \varepsilon(C+\eta\|y\|), \quad \forall \tau\in[0,1].\label{zi-exp}
	\end{align} 
\end{claim}
\begin{proof}
Let $\varepsilon>0$. The existence of $\delta$ and $\bar{\ell}:=\lfloor\frac{\ell}{\delta}\rfloor+1$ was already stated in the above computations. To prove inequality \eqref{zi-exp}, let us proceed by iteration as follows.

For $i=0,$ in view of \eqref{Neutral-NN-zt-s-p} and \eqref{L0-z0}, for any $s\in [-\delta,0],$
\begin{align*}
\|z(\tau,s)-z_0(\tau)\|&=\|z(\tau,s)-z(\tau,\ell-\bar{\ell}\delta)\|, \ \forall \tau\in [0,1]\\
&=\|L(\tau,s)y-L(\tau,\ell-\bar{\ell}\delta)y\|,\ \forall \tau\in [0,1].
\end{align*}
Since $s\in [-\delta,0]$ and $\bar{\ell}:=\lfloor\frac{\ell}{\delta}\rfloor+1,$ we have $|s-(\ell-\bar{\ell}\delta)|\leq \delta.$ Then, by invoking \eqref{L-exp*} we get
\begin{align*}
\|z(\tau,s)-z_0(\tau)\|\leq \varepsilon \|y\|,\ \forall \tau\in [0,1].
\end{align*}

For $i=1,$ we have from \eqref{wi-zi} that for any $\tau\in [0,1]$
\begin{align*}
\|z(\tau,s)-z_1(\tau)\|=\|z(\tau,s)-z(\tau,0)\|, \ \forall s\in [0, \delta].
\end{align*} 
Using the expressions  \eqref{Neutral-NN-zt-s-p}, \eqref{Neutral-NN-zt-s*} and the fact that $\phi$ is globally Lipschitz, we get for any $\tau\in [0,1],$ and any $s\in [0,\delta],$
\begin{align*}
&\|z(\tau,s)-z_1(\tau)\|=\left\|\phi\left(s,\int_0^1 w(\tau,\nu,s)z(\nu,s-\delta)d\nu\right)-\phi\left(0,\int_0^1 w(\tau,\nu,0)z(\nu,-\delta)d\nu\right)\right\|\\
&\leq C_{\phi}\bigg(|s|+\bigg\|\int_0^1 (w(\tau,\nu,s)z(\nu,s-\delta) -w(\tau,\nu,0)z(\nu,-\delta))d\nu\bigg\|\bigg)\\
&\leq C_{\phi}\left(\delta+\left\|\int_0^1 ((w(\tau,\nu,s)- w(\tau,\nu,0))z(\nu,s-\delta))d\nu\right\|+\left\|\int_0^1 w(\tau,\nu,0)(z(\nu,s-\delta)- z(\nu,-\delta))d\nu\right\|\right)\\
&\leq C_{\phi}\left(\delta+\left\|\int_0^1 (w(\tau,\nu,s)-w(\tau,\nu,0))L(\nu,s-\delta)yd\nu\right\|\left\|\int_0^1 w(\tau,\nu,0)(L(\nu,s-\delta)-L(\nu,-\delta))yd\nu\right\|\right)\\
&\leq C_{\phi}\left(\delta+\|L\|_{\infty}\int_0^1 \left\|w(\tau,\nu,s)-w(\tau,\nu,0)\right\|\|y\|d\nu+\int_0^1 \|w\|_{\infty}\left\|L(\nu,s-\delta)-L(\nu,-\delta)\right\|\|y\|d\nu\right).
\end{align*}
Invoking, inequalities \eqref{L-exp*}, \eqref{w-exp} and assuming with no loss of generality that $\delta\leq \varepsilon,$ there exist $C_1,\eta_1>0$ such that for any $\tau\in [0,1],$ and any $s\in [0,\delta],$
\begin{align}
\|z(\tau,s)-z_1(\tau)\|&\leq \varepsilon C_{\phi}(1+(\|L\|_{\infty}+\|w\|_{\infty})\|y\|)\nonumber\\
&:=\varepsilon(C_1+\eta_1\|y\|).\label{z1-exp}
\end{align}
Similarly, for $i=2,$ we may perform the same reasoning. First notice that for any $\tau\in [0,1]$ and any $s\in [\delta, 2\delta],$
\begin{align*}
\|z(\tau,s)-z_2(\tau)\|=\|z(\tau,s)-z(\tau,\delta)\|.
\end{align*} 
Using \eqref{Neutral-NN-zt-s*} and the fact that $\phi$ is globally Lipschitz, we get by performing similarly as above that for any $\tau\in [0,1],$ and any $s\in [\delta,2\delta],$
\begin{align*}
\|z(\tau,s)-z_2(\tau)\|
% 	=\left\|\phi\left(s,\int_0^1 w(\tau,\nu,s)z(\nu,s-\delta)d\nu\right)\right.\\
% 	&\left.-\phi\left(\delta,\int_0^1 w(\tau,\nu,\delta)z(\nu,0)d\nu\right)\right\|\\
% 	&\leq C_{\phi}\left\|\int_0^1 w(\tau,\nu,s)z(\nu,s-\delta)d\nu-\int_0^1 w(\tau,\nu,\delta)z(\nu,0)d\nu\right\|\\
% 	&\leq C_{\phi}\left(\left\|\int_0^1 w(\tau,\nu,s)z(\nu,s-\delta)d\nu-\int_0^1 w(\tau,\nu,\delta)z(\nu,s-\delta)d\nu\right\|\right.\\
% 	&\left.+\left\|\int_0^1 w(\tau,\nu,\delta)z(\nu,s-\delta)d\nu-\int_0^1 w(\tau,\nu,\delta)z(\nu,0)d\nu\right\|\right)\\
% 	&\leq C_{\phi}\left(\left\|\int_0^1 (w(\tau,\nu,s)-w(\tau,\nu,\delta))z(\nu,s-\delta)d\nu\right\|\right.\\
% 	&\left.+\left\|\int_0^1 w(\tau,\nu,\delta)(z(\nu,s-\delta)-z(\nu,0))d\nu\right\|\right)\\
&\leq C_{\phi}\bigg(\int_0^1 \|w\|_{\infty}\left\|z(\nu,s-\delta)-z(\nu,0)\right\|d\nu\\
&\hspace{0.4cm}+\int_0^1 \left\|w(\tau,\nu,s)-w(\tau,\nu,\delta)\right\|\|z(\nu,s-\delta)\|d\nu+2\delta\bigg).
\end{align*}
Invoking the inequalities \eqref{z-Hadamard-est},  \eqref{w-exp} and \eqref{z1-exp}, there exist $C_2, \eta_2>0$ such that for any $\tau\in [0,1],$ and any $s\in [\delta,2\delta],$
\begin{align*}
\|z(\tau,s)-z_2(\tau)\|&\leq \varepsilon C_{\phi}(2+c\|y\|+(C_{1}+\eta_1\|y\|)\|w\|_{\infty})\nonumber\\
&:=\varepsilon(C_2+\eta_2\|y\|).
\end{align*} 
Thus, based on the same reasoning, it holds by iteration that for any $i\in\{1,\ldots,\bar{\ell}\},$ there exist $C_i,\eta_i>0$ such that for any $\tau\in [0,1],$ and $s\in [(i-1)\delta,i\delta],$
\begin{align*}
\|z(\tau,s)-z_i(\tau)\|\leq \varepsilon(C_i+\eta_i\|y\|).
\end{align*}
The inequality \eqref{zi-exp} then holds with $C:=\max C_i,\ \eta:=\max \eta_i$ and this completes the proof of Claim~\ref{Claim-zi}.
\end{proof}	
%\endproof

\subsubsection{Proof of \eqref{u-ub}}

We consider $y\in \mathbb{R}^n,$ and by using \eqref{Neutral-NN-u*} and \eqref{u-get} we have that
\begin{align*}
\|u-\bar{u}\|=\left\|\int_0^1 \overline{w}(\tau)z(\tau,\ell)d\tau-\int_0^1 w_{\bar{\ell}+1}(\tau)z_{\bar{\ell}}(\tau)d\tau\right\|.
\end{align*} 
Using the fact that $w_{\bar{\ell}+1}:=\overline{w}$ and \eqref{wi-zi}, we obtain
\begin{align*}
\|u-\bar{u}\|&=\left\|\int_0^1 \overline{w}(\tau)(z(\tau,\ell)-z(\tau,(\bar{\ell}-1)\delta))d\tau\right\|\\
&\leq \|\overline{w}\|_{\infty}\|z(\cdot,\ell)-z(\cdot,(\bar{\ell}-1)\delta)\|_{\infty}.
\end{align*}
Since by construction of $\bar{\ell},$ $\ell\in [(\bar{\ell}-1)\delta,\bar{\ell}\delta],$  we get by using Claim~\ref{Claim-zi}, that
\begin{align*}
\|u-\bar{u}\|\leq \varepsilon\|\overline{w}\|_{\infty}(C+\eta\|y\|).
\end{align*}
Thus, since $\varepsilon$ can be picked arbitrary small, the inequality \eqref{u-ub} follows for any $y\in B(0,R),$ with $R>0.$ 

\subsection{Proof of Theorem~\ref{Theo-homogene}}\label{Sec-Proof-homo}
Let $\delta\in(0,1].$ 
We denote by $L$ the function defined as for all $(\tau,r)\in [0,1]\times [-\delta,0],$ 
\begin{align}
L_N(\tau,r)=L_0(\tau)+\frac{r(r+\delta)}{\bar{\ell}_N}.\label{The-L}
\end{align} 
%This is a continuous sequence of functions since, the functions $L_0$ and $r\mapsto r(r+i_N\delta_N)$ are continuous. 
%Moreover for any $\tau\in [0,1],$ any $[-\delta+(i_N-1)\delta_N,-\delta_N+i_N\delta_N],$
%\begin{align}
%\|L_N(\tau,r)-L(\tau,0)\|\leq 2\delta_N^2.\label{Ldefest}
%\end{align}
% and $z$ defined as
%\begin{align}
%z(\tau,r)=L(\tau,r)y, \quad \forall r\in [-\delta,0].\label{ztaur*}
%\end{align} 
%Indeed, it holds from \eqref{The-L} and \eqref{ztaur} that for any $r\in [-\delta,0],$
%\begin{align}
%\|z(\tau,r)-\bm{z}_{\ell_N}(\tau,r)\|\leq \delta_N\|y\|,
%\end{align} where $\delta_N=(\delta/\ell_N)\to 0,$ as $\ell_N\to \infty.$
Let $\delta_N:=(\delta/\bar{\ell}_N)$ and let us call $\bm{z}_{\bar{\ell}_N}$ the uniformly bounded sequence defined by,  for all $r\in[-\delta+(i_N-1)\delta_N,-\delta+i_N\delta_N]$
\begin{align}
\bm{z}_{\bar{\ell}_N}(\tau,r)=L_N(\tau,r)y, \ \tau\in[0,1].\label{ztaur}
\end{align}
We now define the following interpolating functions of the sequences $(w_{1},\ldots,w_{\bar{\ell}_N})_{N\in \mathbb{N}^*},$ $(\Phi_{1},\ldots,\Phi_{\bar{\ell}_N})_{N\in \mathbb{N}^*}.$ For any $N\in \mathbb{N}^*,$ and any $s\in [(i_N-1)\delta_N,i_N\delta_N],$ $i_N\in \{1,\ldots,\bar{\ell}_N\},$
\begin{subequations}
	\begin{align}
	\bm{w}_{\bar{\ell}_N}[s]&:=w_{i_N}+\frac{s-i_N\delta_N}{\delta_N}(w_{i_N}-w_{i_N-1}),\\
	\bm{\Phi}_{\bar{\ell}_N}[s]&:=\Phi_{i_N}+\frac{s-i_N\delta_N}{\delta_N}(\Phi_{i_N}-\Phi_{i_N-1}),\\
	\bm{z}_{\bar{\ell}_N}[s]&:=
	z_{i_N}+\frac{s-i_N\delta_N}{\delta_N}(z_{i_N}-z_{i_N-1}).\label{interpolation3}
	\end{align}\label{interpolation}
\end{subequations} 
It is straightforward to see that
\begin{align*}
\bm{w}_{\bar{\ell}_N}[i_N\delta_N]=w_{i_N},\ \bm{\Phi}_{\bar{\ell}_N}[i_N\delta_N]=\Phi_{i_N}, \ \bm{z}_{\bar{\ell}_N}[i_N\delta_N]=z_{i_N}.
\end{align*}
Thus, thanks to \eqref{zik-app}, it holds that for any $i_N\in \{1,\ldots,\bar{\ell}_N\},$
\begin{align*}
z_{i_N}(\tau)&=\Phi_{i_N}\left(\int_{0}^{1}w_{i_N}(\tau,\nu)z_{i_N-1}(\nu)d\nu\right), \ \tau\in [0,1].
\end{align*}
This with \eqref{interpolation} yields the following: for any $s\in [(i_N-1)\delta_N,i_N\delta_N],$ $i_N\in \{1,\ldots,\bar{\ell}_N\},$
\begin{align*}
\bm{z}_{\bar{\ell}_N}(\tau,s)-\frac{\Delta z_{i_N}}{\delta_N} (s-i_N\delta_N)=\bm{\Phi}_{\bar{\ell}_N}\bigg(s,\int_{0}^{1}\bm{w}_{\bar{\ell}_N}(\tau,\nu,s)\bm{z}_{\bar{\ell}_N}(\nu,s-\delta)d\nu+\eta_{\bar{\ell}_N}(\tau,s)\bigg)\\
-\frac{\Delta \Phi_{i_N}}{\delta_N} (s-i_N\delta_N)
\end{align*} where $\Delta z_{i_N}=z_{i_N}-z_{i_N-1},$ $\Delta \Phi_{i_N}:=\Phi_{i_N}-\Phi_{i_N-1},$ and 
\begin{align}
\eta_{\bar{\ell}_N}(\tau,s):=\int_0^1\bigg(w_{i_N}(\tau,\nu)z_{i_N-1}(\nu)-\bm{w}_{\bar{\ell}_N}(\tau,\nu,s)\bm{z}_{\bar{\ell}_N}(\nu,s-\delta)\bigg)d\nu.\label{etalN}
\end{align}
Notice that $\Delta z_{i_N}=\Delta \Phi_{i_N}$ from \eqref{zik-app}. Then, it follows that for any $s\in [(i_N-1)\delta_N,i_N\delta_N],$ $i_N\in \{1,\ldots,\bar{\ell}_N\}$
\begin{align}
\bm{z}_{\bar{\ell}_N}(\tau,s)=\bm{\Phi}_{\bar{\ell}_N}\bigg(s,\int_{0}^{1}\bm{w}_{\bar{\ell}_N}(\tau,\nu,s)\bm{z}_{\bar{\ell}_N}(\nu,s-\delta)d\nu+\eta_{\bar{\ell}_N}(\tau,s)\bigg).\label{zln}
\end{align}
%In the previous inequality, $\bm{z}_{\ell_N}(\nu,s-\delta+\delta_N)$ refers to \eqref{ztaur}.
Let us now show that the sequence $\eta_{\bar{\ell}_N}$ converges uniformly to $0$ as $\bar{\ell}_N$ tends to infinity. First, we assume that $y\in \mathcal{C}$ a given compact set in $\mathbb{R}^n.$ In view of \eqref{etalN}, for any $\tau\in [0,1],$ $s\in [(i_N-1)\delta_N,i_N\delta_N],$ $i_N\in \{1,\ldots,\bar{\ell}_N\},$
\begin{align*}
&\|\eta_{\bar{\ell}_N}(\tau,s)=\bigg\|\int_0^1\bigg(w_{i_N}(\tau,\nu)z_{i_N-1}(\nu)-\bm{w}_{\bar{\ell}_N}(\tau,\nu,s)\bm{z}_{\bar{\ell}_N}(\nu,s-\delta)\bigg)d\nu\bigg\|\\
&=\bigg\|\int_0^1w_{i_N}(\tau,\nu)(z_{i_N-1}(\nu)-\bm{z}_{\bar{\ell}_N}(\nu,s-\delta))d\nu-\int_0^1(\bm{w}_{\bar{\ell}_N}(\tau,\nu,s)-w_{i_N}(\tau,\nu))\bm{z}_{\bar{\ell}_N}(\nu,s-\delta)d\nu\bigg\|.
%&\leq\int_0^1\|w_{i_N}(\tau,\nu)\|\|z_{i_N-1}(\nu)-\bm{z}_{\bar{\ell}_N}(\nu,s-\delta)\|d\nu\\
%&\hspace{0.2cm}+\int_0^1\|\bm{w}_{\bar{\ell}_N}(\tau,\nu,s)-w_{i_N}(\tau,\nu)\| \|\bm{z}_{\bar{\ell}_N}(\nu,s-\delta)\|d\nu.
\end{align*} 
Since the sequences $(w_{1},\ldots,w_{\bar{\ell}_N})_{N\in \mathbb{N}^*},$ and $(\bm{z}_{\bar{\ell}_N})_{N\in \mathbb{N}^*}$  are uniformly bounded, we get that 
\begin{align}
\|\eta_{\bar{\ell}_N}(\tau,s)\|&\leq w_{\infty}\int_0^1\|z_{i_N-1}(\nu)-\bm{z}_{\bar{\ell}_N}(\nu,s-\delta)\|d\nu +z_{\infty}\int_0^1\|\bm{w}_{\bar{\ell}_N}(\tau,\nu,s)-w_{i_N}(\tau,\nu)\| d\nu,\label{eta-b1}
\end{align}
where
\begin{align*}
w_{\infty}:=\max_{N\in \mathbb{N}^*}\|w_{i_N}\|_{\infty}, \ z_{\infty}:=\max_{N\in \mathbb{N}^*}\|\bm{z}_{\bar{\ell}_N}\|_{\infty}.
\end{align*}
From \eqref{interpolation}, it holds that for any $\tau\in[0,1],$ any $s\in [(i_N-1)\delta_N,i_N\delta_N],$ $i_N\in \{1,\ldots,\bar{\ell}_N\},$
\begin{align*}
\|\bm{w}_{\bar{\ell}_N}(\tau,\nu,s)-w_{i_N}(\tau,\nu)\|\leq \|w_{i_N}-w_{i_N-1}\|_{\infty}.
\end{align*}
This, combining with \eqref{hypo-wi} ensures that
\begin{align*}
\|\bm{w}_{\bar{\ell}_N}(\tau,\nu,s)-w_{i_N}(\tau,\nu)\|\leq \frac{1}{\bar{\ell}_N}.
\end{align*}
Thus, we get from \eqref{eta-b1} that for any $\tau\in [0,1],$ $s\in [(i_N-1)\delta_N,i_N\delta_N],$ $i_N\in \{1,\ldots,\bar{\ell}_N\},$
\begin{align}
\|\eta_{\bar{\ell}_N}(\tau,s)\|\leq w_{\infty}\int_0^1\|z_{i_N-1}(\nu)-\bm{z}_{\bar{\ell}_N}(\nu,s-\delta)\|d\nu+\frac{z_{\infty}}{\bar{\ell}_N}.\label{b1etaln}
\end{align}

Using \eqref{syst-CNN-app}, \eqref{The-L} and \eqref{ztaur}, we have for any $s\in [-\delta,0],$
\begin{align}
\|z_0(\nu)-\bm{z}_{\bar{\ell}_N}(\nu,s-\delta)\|&=\|L(\nu)y-L_N(\nu,s-\delta)y\|\nonumber\\
&\leq \frac{2\delta^2}{\bar{\ell}_N}\|y\|.\label{C1*}
\end{align} 
Thus, for $i_N=1,$ i.e. for $s\in [0,\delta_N],$ we get
\begin{align*}
\|z_{i_N-1}(\nu)-\bm{z}_{\bar{\ell}_N}(\nu,s-\delta)\|
&=\|z_0(\nu)-\bm{z}_{\bar{\ell}_N}(\nu,s-\delta)\|\\
&\leq \frac{2\delta^2}{\bar{\ell}_N}\|y\|.
\end{align*}
For $i_N=2,$ i.e. $s\in [\delta_N,2\delta_N],$ by using  \eqref{C1*} we have
\begin{align}
\|z_{i_N-1}(\tau)-\bm{z}_{\bar{\ell}_N}(\tau,s-\delta)\|
&=\|z_{1}(\tau)-\bm{z}_{\bar{\ell}_N}(\tau,s-\delta)\|\nonumber\\
&\leq \|z_{1}(\tau)-z_{0}(\tau)\|+\|z_0(\tau)-z_{\bar{\ell}_N}(\tau,s-\delta)\|\nonumber\\
&\leq \frac{2\delta^2}{\bar{\ell}_N}\|y\|+\|z_1-z_0\|_{\infty}.\label{1o1}
\end{align}
%Using \eqref{C1*}, it follows that 
%\begin{align}
%\|z_{i_N-1}(\tau)-\bm{z}_{\bar{\ell}_N}(\tau,s-\delta)\|\leq \frac{2\delta^2}{\bar{\ell}_N}\|y\|+\|z_1-z_0\|_{\infty}.\label{1o1}
%\end{align}
%In view of \eqref{etalN}, we may notice that $\eta_{\bar{\ell}_N}(\tau,0)=0$ (because $\bm{w}_{\bar{\ell}_N}[0]=w_{1},$ $\bm{z}_{\bar{\ell}_N}[-\delta]=z_{0}$). So using \eqref{zln},
%\begin{align}
%\bm{z}_{\bar{\ell}_N}(\tau,0)=\bm{\Phi}_{\bar{\ell}_N}\bigg(0,\int_{0}^{1}\bm{w}_{\bar{\ell}_N}(\tau,\nu,0)\bm{z}_{\bar{\ell}_N}(\nu,-\delta)d\nu\bigg).\label{for-conti}
%\end{align}
%Since from \eqref{interpolation}, we have $\bm{z}_{\bar{\ell}_N}[0]=z_0,$ $\bm{\Phi}_{\bar{\ell}_N}[0]=\Phi_0$ and $\bm{w}_{\bar{\ell}_N}[0]=w_0,$ it follows that
Let us recall that the assumption \eqref{cond-homo-th6} and \eqref{syst-CNN-app} ensure that
\begin{align*}
z_0(\tau)=\Phi_0\bigg(\int_0^1 w_0(\tau,\nu)z_0(\nu)d\nu\bigg).
\end{align*}
Thus, it follows that,
\begin{align*}
\|z_{1}(\tau)-z_{0}(\tau)\|\leq \bigg\|\Phi_{1}\left(\int_{0}^{1}w_{1}(\tau,\nu)z_{0}(\nu)d\nu\right)-\Phi_{0}\left(\int_{0}^{1}w_{0}(\tau,\nu)z_{0}(\nu)d\nu\right)\bigg\|.
%\\
%&\leq \bigg\|\Phi_{1}\left(\int_{0}^{1}w_{1}(\tau,\nu)z_{0}(\nu)d\nu\right)\\
%&\hspace{2.5cm}-\Phi_{0}\left(\int_{0}^{1}w_{1}(\tau,\nu)z_{0}(\nu)d\nu\right)\bigg\|\\
%&\hspace{2ex} +\bigg\|\Phi_{0}\left(\int_{0}^{1}w_{1}(\tau,\nu)z_{0}(\nu)d\nu\right)\\
%&\hspace{2.5cm}-\Phi_{0}\left(\int_{0}^{1}w_{0}(\tau,\nu)\bm{z}_{\bar{\ell}_N}(\nu,-\delta)d\nu\right)\bigg\|.
\end{align*}
Since $w_0=w_1$ by assumption, we invoke the assumption \eqref{hypo-wi} and we get
\begin{align}
\|z_{1}(\tau)-z_{0}(\tau)\|&\leq \frac{1}{\bar{\ell}_N}.\label{2o1}
\end{align}
%Since from \eqref{zok-app}, \eqref{The-L} and \eqref{ztaur}, $\bm{z}_{\bar{\ell}_N}[-\delta]=L_0y=z_0,$ we get
%\begin{align}
%\|z_{1}(\tau)-z_{0}(\tau)\|
%&\leq\frac{1}{\bar{\ell}_N}+\|z_{0}\|_{\infty}\int_0^1\|w_{1}(\tau,\nu)-w_{0}(\tau,\nu)\|d\nu\nonumber\\ 
%&\leq\frac{1+\|L_{0}\|_{\infty}\|y\|}{\bar{\ell}_N}:=\frac{k_1}{\bar{\ell}_N},\label{2o1}
%\end{align}
We thus get from \eqref{1o1} that for $i_N=2,$
\begin{align*}
\|z_{i_N-1}(\tau)-\bm{z}_{\bar{\ell}_N}(\tau,s-\delta)\|\leq\frac{1+2\delta^2\|y\|}{\bar{\ell}_N}.
\end{align*}
For $i_N=3,$ i.e. $s\in [2\delta_N,3\delta_N],$ by using \eqref{C1*} and \eqref{2o1}
\begin{align}
\|z_{i_N-1}(\tau)-\bm{z}_{\bar{\ell}_N}(\tau,s-\delta)\|&=\|z_2(\tau)-\bm{z}_{\bar{\ell}_N}(\tau,s-\delta)\|\nonumber\\
&\leq \|z_2(\tau)-z_1(\tau)\|+\|z_1(\tau)-z_0(\tau)+\|z_0(\tau)-\bm{z}_{\bar{\ell}_N}(\tau,s-\delta)\|\nonumber\\
&\leq \|z_2(\tau)-z_1(\tau)\|+\frac{1}{\bar{\ell}_N}+\frac{2\delta^2}{\bar{\ell}_N}\|y\|.\label{3o1}
\end{align}
By virtue of \eqref{zik-app} and invoking the assumption \eqref{hypo-wi} we have
\begin{align*}
\|z_2(\tau)-z_1(\tau)\|&=\bigg\|\phi_2\left(\int_0^1 w_2(\tau,\nu)z_1(\nu)d\nu\right)-\phi_1\left(\int_0^1w_1(\tau,\nu)z_0(\nu)d\nu\right)\bigg\|\\
&\leq \bigg\|\phi_2\left(\int_0^1 w_2(\tau,\nu)z_1(\nu)d\nu\right)-\phi_1\left(\int_0^1 w_2(\tau,\nu)z_1(\nu)d\nu\right)\bigg\|\\
&+\bigg\|\phi_1\left(\int_0^1 w_2(\tau,\nu)z_1(\nu)d\nu\right)-\phi_1\left(\int_0^1w_1(\tau,\nu)z_0(\nu)d\nu\right)\bigg\|\\
&\leq \frac{1}{\bar{\ell}_N}+\bigg\|\int_0^1(w_2(\tau,\nu)z_1(\nu)-w_1(\tau,\nu)z_0(\nu)
)d\nu\bigg\|.
\end{align*} 
Now using \eqref{2o1} and assumption \eqref{hypo-wi} again, we obtain
\begin{align*}
\|z_2(\tau)-z_1(\tau)\|
&\leq \frac{1}{\bar{\ell}_N}+\bigg\|\int_0^1w_2(\tau,\nu)(z_1(\nu)-z_0(\nu)
)d\nu\bigg\| +\bigg\|\int_0^1(w_2(\tau,\nu)-w_1(\tau,\nu))z_0(\nu)
d\nu\bigg\|\\
 &\leq \frac{1}{\bar{\ell}_N}+w_{\infty}\int_0^1\|z_1(\nu)-z_0(\nu)
\|d\nu +\|z_0\|_{\infty}\int_0^1\|w_2(\tau,\nu)-w_1(\tau,\nu)\|
d\nu\\
&\leq \frac{1}{\bar{\ell}_N}+\frac{1}{\bar{\ell}_N}w_{\infty}+\frac{1}{\bar{\ell}_N}\|z_0\|_{\infty}.
\end{align*}
This combining with \eqref{3o1} gives that for $i_N=3,$ there exists a constant $k>0$ (dependent of $\|y\|$) such that
\begin{align*}
\|z_{i_N-1}(\tau)-\bm{z}_{\bar{\ell}_N}(\tau,s-\delta)\|\leq \frac{k}{\bar{\ell}_N}.
\end{align*}
Thus, by iterating this reasoning, we get that there exists constants $c,$ such that for any $N\in \mathbb{N}^*,$  $i_N\in \{1,\ldots,\bar{\ell}_N\},$ $s\in [(i_N-1)\delta_N,i_N\delta_N],$ $\tau\in [0,1],$
\begin{align}
\|z_{i_N-1}(\tau)-\bm{z}_{\bar{\ell}_N}(\tau,s-\delta)\|\leq\frac{c}{\bar{\ell}_N}.\label{C*}
\end{align}
This combining with \eqref{b1etaln} ensures that
\begin{align*}
\|\eta_{\bar{\ell}_N}(\tau,s)\|\leq \frac{cw_{\infty}+z_{\infty}}{\bar{\ell}_N}.
\end{align*}
By tending $\bar{\ell}_N$ to $\infty$ (i.e $N$ to $\infty$), we get that the sequence $\eta_{\bar{\ell}_N}$ converges uniformly to $0.$ 

Moreover, since the sequences $(w_{1},\ldots,w_{\bar{\ell}_N})_{N\in \mathbb{N}^*},$ $(\Phi_{1},\ldots,\Phi_{\bar{\ell}_N})_{N\in \mathbb{N}^*},$ are uniformly bounded and equicontinuous, by invoking Arzelà-Ascoli theorem on the compact set $[0,\delta],$ there exist functions $w$, $\Phi$  and a sub-sequence of  $(w_{1},\ldots,w_{\bar{\ell}_N})_{N\in \mathbb{N}^*},$ $(\Phi_{1},\ldots,\Phi_{\bar{\ell}_N})_{N\in \mathbb{N}^*},$ which converge to $w$,$ \Phi$ respectively. Therefore there exists $z$ which is the limit of the converging subsequence of $\bm{z}_{\bar{\ell}_N}$ when $\bar{\ell}_N$ tend to $\infty.$

In particular, by using these uniform convergences, we get from \eqref{zln} that for any $\tau\in [0,1],$
\begin{align*}
z(\tau,r)&=L(\tau,r)y, \quad \forall r\in [-\delta,0],\\
z(\tau,s)&=\Phi\bigg(s,\int_{0}^{1}w(\tau,\nu,s)z(\nu,s-\delta)d\nu\bigg),\ s\in [0,\delta],
\end{align*} where $L(\tau,r)=L_0(\tau).$ 
In view of \eqref{interpolation3} and \eqref{zln}, we have
\begin{align*}
\bm{z}_{\bar{\ell}_N}(\tau,0)&=\bm{\Phi}_{\bar{\ell}_N}\bigg(0,\int_{0}^{1}\bm{w}_{\bar{\ell}_N}(\tau,\nu,0)\bm{z}_{\bar{\ell}_N}(\nu,-\delta)d\nu\bigg)=z_0(\tau)
\end{align*} which by uniform convergence and \eqref{The-L}-\eqref{ztaur}, gives that
\begin{align*}
\Phi\bigg(0,\int_{0}^{1}w(\tau,\nu,0)z(\nu,-\delta)d\nu\bigg)=L(\tau,0)y.
\end{align*}
This shows that $z(\tau,\cdot)$ is continuous at $0$ and thus on $[-\delta,\delta].$ The function $z$ can then be extended continuously to $[0,\infty).$ 

 Let us denote by $(\tilde{z}_{\bar{\ell}_N})_N$ and $\tilde{\bm{z}}_{\bar{\ell}_N})_N$ the converging subsequences of $(z_{\bar{\ell}_N})_N$ and $(\bm{z}_{\bar{\ell}_N})_N$ respectively. We also denote by $(\tilde{u}_{N})_N$ the corresponding subsequence of $(u_{N})_N.$ Thus thanks to \eqref{uk-app},
 \begin{align*}
 \tilde{u}_N=\int_0^1 \overline{w}(\tau)\tilde{z}_{\bar{\ell}_N}(\tau)d\tau.
 \end{align*}
 We recall that the fact that the sequences $(\Phi_1,\ldots,\Phi_{\bar{\ell}_N})_N,$ $(w_1,\ldots,w_{\bar{\ell}_N})_N$ are bounded of variation induces that the sequence $(\tilde{\bm{z}}_{\bar{\ell}_N})_N$ is of bounded variation and thus $z$ by uniform convergence. This ensures that $z$ is uniformly bounded with respect to $s,$ and in particular
 \begin{align*}
 \lim_{s\to+\infty} z(\tau,s)<\infty, \quad \forall \tau\in [0,1].
 \end{align*}
 We then define an output $u$ as
 \begin{align*}
 u&=\int_0^1 \overline{w}(\tau)\lim_{s\to+\infty}z(\tau,s)d\tau,
 \end{align*} 
 For any $N\in \mathbb{N}^*,$ 
\begin{align*}
\|u-\tilde{u}_N\|&=\bigg\|\int_0^1 \overline{w}(\tau)(\lim_{s\to+\infty}z(\tau,s)-\tilde{z}_{\bar{\ell}_N}(\tau))d\tau\bigg\|\\
&\leq \|\overline{w}\|_{\infty}\int_0^1\large(\lim_{s\to+\infty}\|z(\tau,s)-\tilde{\bm{z}}_{\bar{\ell}_N}(\tau,s)\|+\lim_{s\to+\infty}\|\tilde{\bm{z}}_{\bar{\ell}_N}(\tau,s)-z_{\bar{\ell}_N}(\tau)\|\large)d\tau.
\end{align*}
Since $\tilde{\bm{z}}_{\bar{\ell}_N}$ converges uniformly to $z,$ it follows that
\begin{align}
\|u-\tilde{u}_N\|&\leq \|\overline{w}\|_{\infty}\bigg(\frac{1}{\bar{\ell}_N}+\int_0^1\lim_{s\to+\infty}\|\tilde{\bm{z}}_{\bar{\ell}_N}(\tau,s)-z_{\bar{\ell}_N}(\tau)\|d\tau\bigg).\label{u-tu}
\end{align}
For any $s>0,$ there exists $N\in \mathbb{N}^*,$ such that $s+\delta\in [\bar{\ell}_N\delta_N,(\bar{\ell}_N+1)\delta_N].$ Then, using \eqref{C*}, it holds that for any $s>0,$ there exists $N>0$ such that
\begin{align*}
\|\tilde{\bm{z}}_{\bar{\ell}_N}(\tau,s)-z_{\bar{\ell}_N}(\tau)\|\leq \frac{c}{\bar{\ell}_N}.
\end{align*}
Thus, there exists $\eta>0$ such that for any $s\geq \eta,$ 
\begin{align*}
\|\tilde{\bm{z}}_{\bar{\ell}_N}(\tau,s)-z_{\bar{\ell}_N}(\tau)\|\to 0,
\end{align*} which means that $\lim_{s\to+\infty}\|\tilde{\bm{z}}_{\bar{\ell}_N}(\tau,s)-z_{\bar{\ell}_N}(\tau)\|=0.$
This combining with \eqref{u-tu} shows that
\begin{align*}
\lim_{N\to+\infty}\|u-u_N\|=0.
\end{align*}
Finally, for any $\ell>0,$ we can replace $z$ by $z\circ \chi$ to re-scale $z$ on $[0,\ell],$ where $\chi: [0,\ell)\to [0,\infty)$ as $\chi(s)=\tan(\frac{\pi}{2\ell}s).$ 
\end{document}